\documentclass[11pt,a4paper]{article}

\usepackage{bbm}
\usepackage{graphicx}
\usepackage{latexsym}
\usepackage{amsmath, amsfonts,amssymb, amsthm, euscript,makeidx, xcolor,mathrsfs}
\usepackage{enumerate}
\usepackage{tabularx}

\usepackage[colorlinks,linkcolor=blue,anchorcolor=green,citecolor=red]{hyperref}

\def\sqr#1#2{{\vcenter{\vbox{\hrule height.#2pt
              \hbox{\vrule width.#2pt height#1pt \kern#1pt \vrule width.#2pt}
              \hrule height.#2pt}}}}
\newcommand{\ind}{\mathbf{1}}
\newcommand{\Fr}{\mathrm{(F}_r\mathrm{)}}
\newcommand{\Xrq}{\mathrm{(X}_{r,q}\mathrm{)}}

\def\5n{\negthinspace \negthinspace \negthinspace \negthinspace \negthinspace }
\def\4n{\negthinspace \negthinspace \negthinspace \negthinspace }
\def\3n{\negthinspace \negthinspace \negthinspace }
\def\2n{\negthinspace \negthinspace }
\def\1n{\negthinspace }

\def\dbD{\mathbb{D}}
\def\dbE{\mathbb{E}}
\def\dbF{\mathbb{F}}

\def\dbH{\mathbb{H}}

\def\dbN{\mathbb{N}}

\def\dbP{\mathbb{P}}

\def\dbR{\mathbb{R}}
\def\dbS{\mathbb{S}}

\def\dbW{\mathbb{W}}

\def\fH{\mathfrak{H}}

\def\={\buildrel \triangle \over =}

\def\a{\alpha}
\def\b{\beta}

\def\t{\tau}

\def\G{\Gamma}

\def\mf{\mathcal{F}}
\def\me{\mathbb{E}}
\def\rd{\,\mathrm d}
\def\bal{\begin{aligned}}
\def\eal{\end{aligned}}
\def\cC{{\cal C}}

\def\cE{{\cal E}}
\def\cF{{\cal F}}
\def\cG{{\cal G}}
\def\cH{{\cal H}}

\def\cL{{\cal L}}

\def\cN{{\cal N}}
\def\cO{{\cal O}}
\def\cP{{\cal P}}

\def\cU{{\cal U}}

\def\no{\noindent}

\def\ms{\medskip}
\def\bs{\bigskip}
\def\q{\quad}
\def\qq{\qquad}

\def\liminf{\mathop{\underline{\rm lim}}}

\def\lan{\langle}
\def\ran{\rangle}

\def\rf{\eqref}

\def\esssup{\mathop{\rm esssup}}

\def\cd{\cdot}
\def\cds{\cdots}

\def\ae{\hbox{\rm a.e.}}
\def\as{\hbox{\rm a.s.}}

\DeclareMathOperator{\Span}{span}

\def\deq{\triangleq}

\def\bde{\begin{definition}\label}
\def\ede{\end{definition}}
\def\be{\begin{equation}}
\def\bel{\begin{equation}\label}
\def\ee{\end{equation}}
\def\beq{\begin{equation*}\begin{aligned}}
\def\eeq{\end{aligned}\end{equation*}}
\def\bt{\begin{theorem}\label}
\def\et{\end{theorem}}
\def\bc{\begin{corollary}\label}
\def\ec{\end{corollary}}
\def\bl{\begin{lemma}\label}
\def\el{\end{lemma}}
\def\bp{\begin{proposition}\label}
\def\ep{\end{proposition}}
\def\bas{\begin{assumption}\label}
\def\eas{\end{assumption}}
\def\br{\begin{remark}\label}
\def\er{\end{remark}}
\def\bex{\begin{example}\label}
\def\ex{\end{example}}
\def\ba{\begin{array}}
\def\ea{\end{array}}
\def\ed{\end{document}}

\def\square#1{\vbox{\hrule\hbox{\vrule height#1%
     \kern#1\vrule}\hrule}}
\def\rectangle#1#2{\vbox{\hrule\hbox{\vrule height#1%
     \kern#2\vrule}\hrule}}

\font\tenbb=msbm10 \font\sevenbb=msbm7 \font\fivebb=msbm5

\newfam\bbfam
\scriptscriptfont\bbfam=\fivebb \textfont\bbfam=\tenbb
\scriptfont\bbfam=\sevenbb

\allowdisplaybreaks  

\newtheorem{theorem}{\hskip 1.3em Theorem}[section]
\newtheorem{definition}[theorem]{\hskip 1.3em Definition}
\newtheorem{proposition}[theorem]{\hskip 1.3em Proposition}
\newtheorem{corollary}[theorem]{\hskip 1.3em Corollary}
\newtheorem{lemma}[theorem]{\hskip 1.3em Lemma}
\newtheorem{remark}[theorem]{\hskip 1.3em Remark}
\newtheorem{example}[theorem]{\hskip 1.3em Example}

\newtheorem{assumption}[theorem]{\hskip 1.3em Assumption}

\makeatletter
   \renewcommand{\theequation}{%
            \thesection.\arabic{equation}}
   \@addtoreset{equation}{section}
\makeatother

\begin{document}

\title{High-Order Wiener Chaos Truncation Error Estimates for the Finite Transposition Method for BSDEs
\thanks{
{This work was partially supported by the National Key R\&D Program of China under grant 2024YFA1013400, the New Cornerstone Investigator Program, 
the National Natural Science Foundation of China under Grants 12271298 and 12671156, and the Taishan Scholars Project under Grant TSTP 20250702.}\ms}
}

\author{Penghui Wang,\thanks{
School of Mathematics, Shandong University, Jinan 250100, China. {\small\it
e-mail:} {\small\tt phwang@sdu.edu.cn}. \ms}
~~~Yanqing Wang,\thanks{
School of Mathematics and Statistics, Southwest University, Chongqing 400715, China.  {\small\it
e-mail:} {\small\tt yqwang@swu.edu.cn}. \ms}~~~
  and~~~
Xu Zhang\thanks{*Corresponding author,
School of Mathematics, Sichuan University, Chengdu 610064, China. {\small\it
e-mail:} {\small\tt zhang$\_$xu@scu.edu.cn}.}}

\date{Dec. 6, 2026}
\maketitle

\begin{abstract}
We establish high-order error estimates for Wiener chaos truncation in the finite transposition method for nonlinear backward stochastic differential equations driven by multidimensional Brownian motion. Under suitable data regularity assumptions, Malliavin derivative estimates yield a squared truncation error of order \(\mathcal{O}(1/[(M+1)M\cdots(M+2-r)])\) for fixed \(r\ge2\), where \(M\) is the chaos truncation order. Combined with the known finite transposition error estimate, this gives a total squared error of order \(\mathcal{O}(\tau+M^{-r})\).
\end{abstract}

\bs

\no{\bf 2020 Mathematics Subject Classification}.
65C30,  
60H35, 
60H10. 

\bs

\no{\bf Key words}. Backward stochastic differential equation, finite transposition method, convergence rate.

\section{Introduction}\label{sec:intro}

This work continues \cite{Wang-Wang-Zhang26} and establishes high-order estimates for the Wiener chaos truncation error in the finite transposition method for the following backward stochastic differential equation (BSDE, for short):
\bel{bsde0}
\left\{
\bal
&\mathrm{d}y(t)=f\bigl(t,y(t),Y(t)\bigr)\rd t+Y(t)\rd W(t),
   \qquad t\in[0,T],\\
&y(T)=\xi\in L^2_{\mf_T}(\Omega;\dbR^n).
\eal
\right.
\ee
Here \(T>0\) is fixed and \(n,d\in\dbN\), 
$
W(t)=\bigl(W^1(t),\cdots,W^d(t)\bigr)^\top$ with $t\in[0,T]$ is an \(\dbR^d\)-valued standard Brownian motion on a complete filtered probability space \((\Omega,\cF,\dbF,\dbP)\). 
Further notation is introduced in Subsection~\ref{notation}.

Numerical methods for forward stochastic differential equations (SDEs) form an important part of stochastic numerical analysis.
Basic schemes include the Euler--Maruyama and Milstein methods, while stochastic Taylor expansions provide higher-order approximations. Their convergence analysis distinguishes strong approximation, which measures errors between coupled exact and numerical solutions, from weak approximation, which measures errors in expectations of test functions. 
Systematic treatments of these methods are given in the monographs of Kloeden and Platen \cite{Kloeden-Platen92} and Milstein \cite{Milstein95}.

For stochastic partial differential equations (SPDEs), time discretization must be combined with approximation in space and, when necessary, of the driving noise. A classical account of the theory is provided by Walsh \cite{Walsh86}.
Early numerical analyses include the implicit scheme of Gy\"ongy and Nualart \cite{Gyongy-Nualart95} for parabolic equations driven by space-time white noise and the time-discretized Galerkin approximations of Grecksch and Kloeden \cite{Grecksch-Kloeden96}. 
Finite element approximations combined with Euler-type time discretizations were subsequently studied in, for example, \cite{Yan05,Walsh05}.
These studies illustrate how solution regularity and the regularity of the driving noise affect the attainable spatial and temporal convergence rates. 

BSDEs originate in the linear adjoint equations arising in stochastic control; see Bismut \cite{Bismut73}.
Pardoux and Peng \cite{Pardoux-Peng90} then established the fundamental existence and uniqueness result for nonlinear BSDEs with Lipschitz generators.
Applications to mathematical finance and the associated analytical techniques are developed in the classical work of El Karoui, Peng, and Quenez \cite{ElKaroui-Peng-Quenez97}.

Numerical approximation of BSDEs requires approximating both components of the adapted solution $(y(\cdot),Y(\cdot))$.
In contrast to forward SDEs and SPDEs with prescribed diffusion coefficients, the martingale integrand $Y(\cdot)$ is an additional unknown.
It arises from the martingale representation theorem and must be determined together with $y(\cdot)$ to ensure adaptedness of the solution.
Early contributions include the method of Douglas, Ma, and Protter \cite{Douglas-Ma-Protter96}, which combines the four-step scheme with numerical approximation of the associated PDE, and the random-time discretization proposed by Bally \cite{Bally97}.
A basic probabilistic approach is to discretize the BSDE backward in time, yielding recursive formulas involving conditional expectations.
Classical convergence analyses of such schemes were provided by Bouchard and Touzi \cite{Bouchard-Touzi04} and Zhang \cite{ZhangJF04}.
In particular, Zhang established an $L^2$-regularity estimate for the martingale integrand and used it to derive convergence rates for a time-discrete scheme.
Hu, Nualart, and Song \cite{Hu-Nualart-Song11} subsequently used Malliavin calculus to obtain regularity and numerical approximation results for BSDEs with general terminal data.
These works demonstrate the central role of solution regularity in numerical analysis: regularity estimates control the errors introduced by time discretization and provide a basis for establishing convergence rates.

For implementation, the conditional expectations arising in time-discrete schemes must usually be approximated.
A classical approach is the regression-based Monte Carlo method of Gobet, Lemor, and Warin \cite{Gobet-Lemor-Warin05}, which estimates conditional expectations by least-squares regression on prescribed basis functions.
Briand and Labart \cite{Briand-Labart14} proposed a different approach combining Picard iteration with truncated Wiener chaos expansions.
The resulting Hermite polynomial representations permit explicit evaluation of conditional expectations and Malliavin derivatives, providing approximations of both solution components.
Deep learning methods have also been developed for high-dimensional Markovian BSDEs and their associated PDEs.
The deep BSDE method of E, Han, and Jentzen \cite{E-Han-Jentzen17} uses neural networks to approximate the martingale integrand and determines the network parameters by minimizing a terminal mismatch loss.
Hur\'e, Pham, and Warin \cite{Hure-Pham-Warin20} proposed deep backward dynamic programming schemes, in which the solution and its martingale integrand are approximated through a sequence of optimization problems solved backward in time.
For a comprehensive survey of numerical methods for BSDEs, we refer to \cite{Chessari-Kawai-Shinozaki-Yamada23}.

For backward stochastic partial differential equations (BSPDEs), spatial approximation leads to systems of BSDEs, and the approximation of the martingale integrand and conditional expectations remains essential.
Wang \cite{Wang16} analyzed a Galerkin approximation of backward stochastic parabolic equations, combined with backward Euler time discretization.
Meanwhile, Dunst and Prohl \cite{Dunst-Prohl16} studied finite element approximations of backward and forward-backward stochastic heat equations and proposed a full discretization using the implicit Euler method and least-squares Monte Carlo approximation. 
Strong convergence rates for space-time finite element discretizations were subsequently established by Prohl and Wang \cite{Prohl-Wang21,Prohl-Wang26}.
The finite transposition method has also been applied to backward stochastic evolution equations arising in stochastic distributed parameter control; see L\"u, Wang, Wang, and Zhang \cite{Lv-Wang-Wang-Zhang22}. For other numerical approaches to BSPDEs, see, for example, \cite{Yang-Zhao20, Li-Tang21,Molla-Qiu23} and the references therein.

\ms
The finite transposition method was introduced in \cite{Wang-Zhang11}. In \cite{Wang-Wang-Zhang26}, the method combines time discretization with Hermite polynomial approximation in normalized Brownian increments. Its accuracy depends on the time step \(\tau=T/N\) and the total Hermite degree \(M\).
\cite[Theorem~4.2]{Wang-Wang-Zhang26} gives a squared error bound of order \(\cO(\tau+(M+1)^{-1})\), while \cite[Remark~4.4]{Wang-Wang-Zhang26} identifies the second-order improvement \(\cO(\tau+[M(M+1)]^{-1})\).
A systematic analysis for arbitrary fixed orders \(r\ge2\) requires corresponding regularity estimates for the solution $(y(\cd),Y(\cd))$ and the composite generator \(F(t)=f(t,y(t),Y(t))\).

This question is analogous to the influence of solution regularity on finite element convergence.
In conforming finite element methods, the attainable convergence rate depends on both the spatial Sobolev regularity of the solution and the approximation properties of the chosen spaces.
For example, for the Poisson problem, standard degree-\(p\) conforming elements on shape-regular meshes yield an \(H^1\)-error of order \(h^p\) when the exact solution belongs to \(H^{p+1}\).
Under the usual \(H^2\)-regularity estimate for the dual problem, the corresponding \(L^2\)-error is of order \(h^{p+1}\); see \cite[Theorems~5.4.4 and~5.4.8]{Brenner-Scott08}.
Thus, sufficient solution regularity allows the method to achieve the convergence order provided by its approximation space.
Here Malliavin differentiability plays a similar role for approximation in Gaussian variables, with \(M\) measuring the total Hermite degree.
The classical connection between Malliavin derivatives and chaos coefficients \cite{Nualart06} converts higher regularity into faster decay of the chaos tail.

For fixed \(r\ge2\), we impose bounded state derivatives of \(f\) through order \(r\) and suitable terminal derivative bounds with one finite moment exponent \(q>2r\,r!\); see Assumptions \(\Fr\) and \(\Xrq\).
We prove Malliavin regularity of both solution components; see Theorem \ref{thm:regularity}.
Under the additional time regularity assumptions \(\mathrm{(P)}\) and \(\mathrm{(T)}\), by choosing \(\xi^\pi=\Gamma_M^N\xi\), we derive the following error estimate for the finite transposition method
\bel{eq:intro-error}
\begin{aligned}
\max_{0\le k\le N}
 \dbE\big[|y_{N,M}(t_k)-y(t_k)|^2\big]
+\dbE\int_0^T
 |Y_{N,M-1}(t)-Y(t)|_F^2\rd t\le
C\Big[\tau+\frac{(M+1-r)!}{(M+1)!}\Big],
\end{aligned}
\ee
for \(M\ge r-1\) and sufficiently large \(N\); see Theorem \ref{thm:FTM}.
The constant \(C\) is independent of \(M\) and $N$.
For fixed \(r\), the squared error is therefore \(\cO(\tau+M^{-r})\).

The main difficulty lies in controlling products of lower-order Malliavin derivatives arising from the nonlinear dependence of the generator on \(Y\), the martingale integrand of the solution.
Related Malliavin regularity and chaos truncation estimates for finite Picard approximations are established in \cite[Lemma~4.10 and Proposition~4.11]{Briand-Labart14}, where the required differentiability order of the data increases with the number of Picard iterations.
To overcome this limitation, we construct smooth approximations of the data and apply Malliavin differentiation to the corresponding Picard iteration equations.
Weighted linear BSDE estimates make the highest-order contribution contractive, while the partition form of the Fa\`a di Bruno formula and the differentiated Clark--Ocone representation control the lower-order products.
The resulting bounds are uniform in both the smoothing and Picard iteration indices, with the differentiability order of the data fixed at \(r\).
Strong convergence and weak closedness of the Malliavin derivative graph then identify the derivatives of the exact solution and its generator.

\ms

The paper is organized as follows.
Section~\ref{sec:preli} introduces the notation and assumptions, recalls the finite transposition method and its error estimate, and collects the Malliavin calculus results and weighted linear BSDE estimates needed for the analysis.
In Section~\ref{sec:smooth}, Subsection~\ref{sec:picard} constructs smooth approximations and establishes uniform derivative bounds.
Subsection~\ref{sec:limit} proves regularity of the exact solution and derives the chaos tail estimate.
Subsection~\ref{sec:finite-error} analyzes finite-dimensional projections and establishes the final convergence theorem.
The Appendix contains the proofs of the terminal approximation and differentiated Picard equations.

\section{Preliminaries}\label{sec:preli}

\subsection{Notation and assumptions}\label{notation}
Denote by $\dbN$ the set of positive integers, and set \(\dbN_0=\dbN\cup\{0\}\).
Let $T>0$ and $d\in\dbN$.
Let $(\Omega,\cF,\dbF,\dbP)$, with
$\dbF=\{\cF_t\}_{t\in[0,T]}$, be a complete filtered
probability space supporting a standard $d$-dimensional
Brownian motion
\[
W(t)=\bigl(W^1(t),\cdots,W^d(t)\bigr)^\top,
\qquad t\in[0,T],
\]
whose components are independent one-dimensional standard
Brownian motions.
We take $\dbF$ to be the usual augmentation of the natural
filtration generated by $W(\cdot)$, and set $\cF=\cF_T$.

For $n\in\dbN$, set
\(
E=\dbR^n,\ E_d=\dbR^{n\times d},\ \cU=E\times E_d.
\)
For the \(\cU\)-valued \((y(t),Y(t))\), the \(\ell\)-th column of \(Y(t)\) is denoted by \(Y^{:\ell}(t)\), then \(Y(t)\rd W(t)=\sum_{\ell=1}^dY^{:\ell}(t)\rd W^\ell(t)\). 
We use the Euclidean norm on \(E\), the Frobenius norm on \(E_d\), and the Hilbert product norm on \(\cU\).

For a fixed \(d\in\dbN\), let
\(\fH=L^2(0,T;\dbR^d)\).
The isonormal Gaussian process over \(\fH\) associated
with \(W(\cdot)\) is defined by
\bel{eq:isonormal}
\dbW(h)=\sum_{\ell=1}^d\int_0^T h^\ell(s)\rd W^\ell(s),
\qquad h\in\fH.
\ee
We identify \(\fH\) with \(L^2(J,\lambda)\), where
\(J=(0,T)\times\{1,\cdots,d\}\) and \(\lambda\) is the
product of Lebesgue measure and counting measure.

Let \(V\) be a real separable Hilbert space.
Throughout, all tensor products of Hilbert spaces
are understood as Hilbert tensor products.
A \(V\)-valued {\em smooth cylindrical} random variable
is a random variable of the form
\[
G=\sum_{i=1}^{L}
\varphi_i\bigl(
\dbW(h_1),\cdots,\dbW(h_m)
\bigr)v_i,
\]
where \(L,m\ge1\), \(v_i\in V\),
\(h_1,\cdots,h_m\in\fH\), and
\(\varphi_i\in C_p^\infty(\dbR^m)\).
Here \(C_p^\infty(\dbR^m)\) denotes the space of
smooth real-valued functions whose derivatives of
all orders, including order zero, have at most
polynomial growth.
Setting
\[
\varphi(x)=\sum_{i=1}^{L}\varphi_i(x)v_i,
\qquad x\in\dbR^m,
\]
we may equivalently write
\[
G=\varphi\bigl(\dbW(h_1),\cdots,\dbW(h_m)\bigr).
\]

For \(j\ge1\), the \(j\)-th order Malliavin derivative
of \(G\) is the
\(\fH^{\otimes j}\otimes V\)-valued random variable
\bel{eq:cylinder}
D^jG
=
\sum_{i_1,\cdots,i_j=1}^{m}
(h_{i_1}\otimes\cdots\otimes h_{i_j})
\otimes
\partial_{i_1}\cdots\partial_{i_j}\varphi
 \bigl(\dbW(h_1),\cdots,\dbW(h_m)\bigr).
\ee

We next introduce the parameter representation of these
derivatives.
For \(a=(\theta,\ell)\in J\), write
\(D_a=D_\theta^\ell\).
For \(j\ge1\) and
\bel{w1208e1}
\mathbf a=(a_1,\cdots,a_j)\in J^j,
\qquad
a_s=(\theta_s,\ell_s),
\qquad
\theta_*(\mathbf a)=\max_{1\le s\le j}\theta_s,
\ee
define
\[
D_{\mathbf a}^jG
=
\sum_{i_1,\cdots,i_j=1}^{m}
\Big(
\prod_{s=1}^{j}h_{i_s}^{\ell_s}(\theta_s)
\Big)
\partial_{i_1}\cdots\partial_{i_j}\varphi
 \bigl(\dbW(h_1),\cdots,\dbW(h_m)\bigr).
\]
Thus, for smooth cylindrical random variables,
\(
D_{\mathbf a}^jG
=
D_{\theta_1}^{\ell_1}\cdots
D_{\theta_j}^{\ell_j}G.
\)
Under the canonical identification
\(
\fH^{\otimes j}\otimes V
\simeq L^2(J^j,\lambda^j;V),
\)
the function \(\mathbf a\mapsto D_{\mathbf a}^jG\)
represents \(D^jG\).
Consequently,
\bel{eq:kernelnorm}
\begin{aligned}
|D^jG|_{\fH^{\otimes j}\otimes V}^2
=
\int_{J^j}|D_{\mathbf a}^jG|_V^2
\,\rd\lambda^j(\mathbf a)
=
\sum_{\ell_1,\cdots,\ell_j=1}^{d}
\int_{(0,T)^j}
\bigl|
D_{\theta_1}^{\ell_1}\cdots
D_{\theta_j}^{\ell_j}G
\bigr|_V^2
\,\rd\theta_1\cdots\rd\theta_j.
\end{aligned}
\ee
All identities involving these parameters are understood
almost everywhere with respect to \(\lambda^j\).

For \(k\ge1\) and \(2\le p<\infty\), denote by
\(\dbD^{k,p}(V)\) the Malliavin--Sobolev space obtained
by completing the space of \(V\)-valued smooth
cylindrical random variables with respect to the norm
\bel{eq:graphnorm}
\|G\|_{\dbD^{k,p}(V)}
=\Bigl(
  \dbE\big[|G|_V^p\big]
  +\sum_{j=1}^k
   \dbE\big[|D^jG|_{\fH^{\otimes j}\otimes V}^p\big]
 \Bigr)^{1/p}.
\ee
By the closability of the Malliavin derivative, this completion
is identified with a subspace of \(L^p(\Omega;V)\), and \(D^jG\)
is defined by closure for \(G\in\dbD^{k,p}(V)\).
The same space is obtained by restricting to bounded smooth
\(\varphi\) with bounded derivatives, since smooth cutoffs
in the finite Gaussian coordinates yield convergence in
the norm \eqref{eq:graphnorm}.
For the scalar construction, closability, and chain rules,
see \cite[Sec.~1.2 and Props.~1.2.1 and~1.2.3]{Nualart06}.

For \(2\leq p<\infty\), a Hilbert space $V$, a deterministic \(t_0\in[0,T]\) and $\beta\geq 0$, let $L^{\beta,p}_\dbF(\Omega;C([t_0,T];V))$ denote the Banach space consisting of all $V$-valued, $\dbF$-adapted continuous processes $u(\cd)$ such that 
\beq
\|u\|_{L^{\beta,p}_\dbF(\Omega;C([t_0,T];V))} \deq \big(\dbE\sup_{t_0\le t\le T}\big|e^{\beta t}u(t)\big|_V^p\big)^{1/p}<\infty,
\eeq
\(L^{\beta,p}_\dbF(\Omega;L^2(t_0,T;V))\) and \(L^{\beta,p}_\dbF(\Omega;L^1(t_0,T;V))\) denote the Banach spaces of \(V\)-valued adapted processes \(v(\cdot)\) and \(g(\cdot)\), respectively, such that
\beq
\|v\|_{L^{\beta,p}_\dbF(\Omega;L^2(t_0,T;V))}
&\deq
\Bigl(\dbE\Bigl(\int_{t_0}^T\big|e^{\beta t}v(t)\big|_V^2\rd t\Bigr)^{p/2}\Bigr)^{1/p}
<\infty,\\
\|g\|_{L^{\beta,p}_\dbF(\Omega;L^1(t_0,T;V))}
&\deq
\Bigl(\dbE\Bigl(\int_{t_0}^T\big|e^{\beta t}g(t)\big|_V\rd t\Bigr)^p\Bigr)^{1/p}
<\infty.
\eeq
When \(\beta=0\), we omit \(\beta\) from the notation and write
\(L^p_\dbF(\Omega;C([t_0,T];V))\),
\(L^p_\dbF(\Omega;L^2(t_0,T;V))\), and
\(L^p_\dbF(\Omega;L^1(t_0,T;V))\), respectively.

\ms
To derive high-order Wiener chaos truncation error estimates, we impose the following assumptions.
Fix an integer \(r\ge2\) and a finite exponent
\bel{eq:qchoice}
q>2r\,r!.
\ee
\begin{enumerate}
\item [{\bf (F$_r$)}]
The generator \(f:[0,T]\times\cU\to E\) is deterministic and Borel
measurable. For every \(t\), \(f(t,\cdot)\) is \(C^r\) with jointly measurable
state derivatives, and
\bel{eq:fdata}
L_0=\sup_t|f(t,0)|<\infty,\qquad
L_j=\sup_{t,u}\|\partial_u^jf(t,u)\|_{\mathrm{op}}<\infty,
\quad 1\le j\le r,
\ee
where \(\partial_u^jf(t,u)\) is viewed as a \(j\)-linear map
from \(\cU^j\) to \(E\), and \(\|\cdot\|_{\mathrm{op}}\)
denotes the corresponding operator norm.

\item [{\bf (X$_{r,q}$)}]
The terminal value is \(\cF_T\)-measurable, \(\xi\in\dbD^{r,q}(E)\), and
\bel{eq:xidata}
K=\|\xi\|_{L^q(\Omega;E)}+
\sum_{j=1}^r\esssup_{\mathbf a\in J^j}
   \|D^j_{\mathbf a}\xi\|_{L^q(\Omega;E)}<\infty .
\ee

\item [{\bf (P)}]
Let $I_\t:\,0=t_0<t_1<\cds<t_N=T$ be a uniform partition of $[0,T]$, where $N\in \dbN$,
$\t=T/N$, and $t_k=k \tau $ for $k=0,1,\cds,N$.

\item [{\bf (T)}]
There exist \(L_f,L_\xi<\infty\) such that
\begin{align}
 |f(t,u)-f(s,u)|&\le L_f|t-s|^{1/2}
 &&s,t\in[0,T],\ u\in\cU,\label{eq:fHolder}\\
 \sum_{\ell=1}^d\dbE\big[|D_\theta^\ell\xi-D_{\theta'}^\ell\xi|^2\big]
   &\le L_\xi|\theta-\theta'|
 &&\text{a.e. }(\theta,\theta')\in(0,T)^2 .\label{eq:xiHolder}
\end{align}

\end{enumerate}

For a given time partition $I_\t$ and each $k=0,1,\cds,N-1$, define
\bel{w1e1}
\bal
&\nu(t)= t_k , &&\q \forall\, t\in [t_k,t_{k+1}),\\
\mbox{and}\q&\mu(t)= t_{k+1},  &&\q \forall\, t\in (t_k,t_{k+1}],\\
\eal
\ee
with the conventions
$
\mu(0)=0,\, \nu(T) = T.
$


\subsection{The finite transposition method and its error estimate}

Write \(\Gamma_M\) for the \(L^2\) orthogonal projection onto the direct
sum of the Wiener chaoses of orders \(0,\cdots,M\).
For a uniform mesh \(I_\t\), let \(I_i=[t_{i-1},t_i)\), and define, with \(e_\ell\) the \(\ell\)-th
canonical basis vector of \(\dbR^d\),
\bel{eq:coordinates}
h_{i,\ell}=\tau^{-1/2}\ind_{I_i}e_\ell,\qquad
Z_{i,\ell}=\dbW(h_{i,\ell})
=\frac{W^\ell(t_i)-W^\ell(t_{i-1})}{\sqrt{\tau}},
\quad 1\le i\le N,\quad 1\le\ell\le d .
\ee
These \(dN\) Gaussian coordinates are independent and standard normal.
Let \(P_N\) denote the orthogonal projection of \(\fH\) onto the span of
the functions \(h_{i,\ell}\). 
We use the same normalization of the Hermite polynomials
as in \cite{Wang-Wang-Zhang26}:
\bel{w1208e2}
H_m(x)
=
\frac{(-1)^m}{m!}e^{x^2/2}
\frac{\rd^m}{\rd x^m}e^{-x^2/2},
\qquad m\in\dbN_0.
\ee
As in \cite{Wang-Wang-Zhang26}, let \(\cH^M(k)\)
denote the scalar space of Hermite polynomials of total degree at most
\(M\) in the coordinates \(Z_{i,\ell}\) with \(i\le k\), and put
\(\cH^M(0)=\dbR\). 
Denote by \(\Gamma_M^N\) the \(L^2\) orthogonal projection onto \(\cH^M(N)\), acting componentwise on vectors and matrices. Set
\beq
\dbH_{N,M}
 =\Big\{\sum_{k=0}^{N-1}v_k\ind_{[t_k,t_{k+1})}:
      v_k\in\cH^M(k)\Big\}.
\eeq
In the following definition of the finite transposition solution, we use the notation $\big[\cH^M(N)\big]^n$, $\dbH_{N,M}^n$, and $\dbH_{N,M-1}^{n\times d}$, where the superscripts $n$ and $n\times d$ indicate the corresponding spaces of $\dbR^n$-valued and $\dbR^{n\times d}$-valued elements, respectively.

\begin{definition}\label{def:FTM}
Let \(N,M\ge1\) and let \(\xi^\pi\in\big[\cH^M(N)\big]^n\).
A pair of processes \((y_{N,M},Y_{N,M-1})\in
\dbH_{N,M}^n\times\dbH_{N,M-1}^{n\times d}\) is a finite transposition
solution with terminal approximation \(\xi^\pi\) 
if, for every $u(\cd)\in \dbH_{N,M}^{n},\,v(\cd)\in \dbH_{N,M-1}^{n\times d}$, the following variational identity holds
\bel{w9e3}
\bal
\me\big[\lan z(T),\xi^\pi\ran\big]
&=\me\int_{0}^T  \Big[ \big\langle z(t), f\big(\nu(t),y_{N,M}(t),Y_{N,M-1}(t)\big)\big\rangle\\
&\qq+ \langle u(t),y_{N,M}(t)\rangle +\langle v(t), Y_{N,M-1}(t)\rangle \Big] \rd t\,,
\eal
\ee
where the test process $z(\cd)$ is defined by:
\bel{w9e4}
z(s)=\int_{0}^{\mu(s)} u(t)\rd t+\int_{0}^{\nu(s)} v(t) \rd W(t)\,,
\ee
and $\mu(\cd)$, $\nu(\cd)$ are given by \eqref{w1e1}.
At the terminal point, the first solution component
is defined by \(y_{N,M}(T)=\xi^\pi\).
\end{definition}

To measure the error, we set
\bel{eq:error}
\cE_{N,M}=
\max_{0\le k\le N}\dbE\big[|y_{N,M}(t_k)-y(t_k)|^2\big]
+\dbE\int_0^T|Y_{N,M-1}(t)-Y(t)|_F^2\rd t.
\ee
The following a priori error estimate for the finite transposition method is established in \cite[Step~2 of the proof of Theorem~4.2]{Wang-Wang-Zhang26}.
\bt{thm-error}
Suppose that Assumptions {\rm\bf(F$_2$)}, {\rm\bf(X$_{2,q}$)} ($q>4$), {\rm\bf(P)} and {\rm\bf(T)} hold, and let $M\in\dbN$ and $N\geq N_*\in\dbN$ for some data-dependent $N_*$. It holds that
\begin{align}
\cE_{N,M}\leq \cC\Big\{\tau +\me\big[|\xi-\xi^\pi|^2\big]+\me \int_0^T\big|f\big(s,y(s),Y(s)\big)-\G_M f\big(s,y(s),Y(s)\big)\big|^2 \rd s\Big\}\,, \label{w1102e2}
\end{align}
where $\big(y(\cd),Y(\cd)\big)$ is the adapted solution of BSDE \rf{bsde0}.
\et

\subsection{Malliavin calculus for multidimensional Brownian motion}\label{sec:malliavin}

The following lemma extends the conditional-expectation identity
in \cite[Proposition~1.2.8]{Nualart06}
to arbitrary orthogonal projections, higher-order derivatives,
and Hilbert-space-valued random variables.
For completeness, we provide a proof.

\begin{lemma}
\label{lem:conditional}
Let \(P:\fH\to\fH\) be an orthogonal projection and let
\(\cG_P=\sigma(\{\dbW(Ph):h\in\fH\}\cup \cN)\), where $\cN$ is the collection of $\dbP$-null sets.
If \(G\in\dbD^{k,p}(V)\), \(k\ge1\) and \(2\le p<\infty\), then
\(\dbE[G\,|\,\cG_P]\in\dbD^{k,p}(V)\) and
\bel{eq:conditional}
D^j\dbE[G\,|\,\cG_P]
 =(P^{\otimes j}\otimes I_V)\dbE[D^jG\,|\,\cG_P],
\qquad 1\le j\le k .
\ee
\end{lemma}

\begin{proof}
We divide the proof into two steps.
We first establish the identity for smooth cylindrical random variables and then extend it to general \(G\in\dbD^{k,p}(V)\) by approximation and closedness.

\noindent\textbf{Step 1.}
First take \(G=\varphi(\dbW(h_1),\cdots,\dbW(h_m))\) smooth cylindrical with \(\varphi\) and its derivatives bounded. Write \(X_i=\dbW(Ph_i)\) and \(R_i=\dbW((I-P)h_i)\).
Since \((I-P)h_i\perp P\fH\), for every finite family \(\{g_b\}_{b\in B}\) in \(\fH\), the Gaussian vector \(R=(R_1,\cds,R_m)\) has zero cross-covariance with \((\dbW(Pg_b))_b\). 
Joint Gaussianity implies that \(R\) is independent of every finite-dimensional cylinder event generated by \(\{\mathbb W(Pg):g\in\mathfrak H\}\). Since these cylinder events form a \(\pi\)-system generating the underlying \(\sigma\)-algebra, the \(\pi\)-\(\lambda\) theorem shows that \(R\) is independent of \(\cG_P\). 

With \(\psi(x)=\dbE[\varphi(x+R)]\), we have \(\dbE[G\,|\,\cG_P]=\psi(X)\). Differentiation under the expectation gives
\beq
 \partial_{i_1}\cdots\partial_{i_j}\psi(X)=
 \dbE[\partial_{i_1}\cdots\partial_{i_j}\varphi(X+R)\,|\,\cG_P].
\eeq
Applying \eqref{eq:cylinder} to
\(\psi(X)=\psi(\dbW(Ph_1),\cdots,\dbW(Ph_m))\), we obtain
\(
D^j\psi(X)
=
\sum_{i_1,\cdots,i_j=1}^m
(Ph_{i_1}\otimes\cdots\otimes Ph_{i_j})
\otimes
\partial_{i_1}\cdots\partial_{i_j}\psi(X).
\)
Substituting the preceding coefficients gives \eqref{eq:conditional}.

\smallskip
\noindent\textbf{Step 2.}
Let \(G\in\dbD^{k,p}(V)\). Choose a sequence of smooth cylindrical
\(V\)-valued random variables \((G_n)_{n\ge1}\) such that
\(G_n\longrightarrow G\) in \(\dbD^{k,p}(V)\).
Set
\beq
&H_n=\dbE[G_n\,|\,\cG_P],
\qquad
H=\dbE[G\,|\,\cG_P],\\
\mbox{and}\q&
K_j=(P^{\otimes j}\otimes I_V)
     \dbE[D^jG\,|\,\cG_P],
\quad 1\le j\le k.
\eeq
By Step~1, \(H_n\in\dbD^{k,p}(V)\) and
\(
D^jH_n=(P^{\otimes j}\otimes I_V)
\dbE[D^jG_n\,|\,\cG_P],\)
for $1\le j\le k$.
Thus, conditional Jensen's inequality and
\(
\|P^{\otimes j}\otimes I_V\|_{\cL(\fH^{\otimes j}\otimes V)}\le1
\)
yield
\beq
&\|H_n-H\|_{L^p(\Omega;V)}
\le\|G_n-G\|_{L^p(\Omega;V)}
\longrightarrow0,\\
\mbox{and}\q&
\|D^jH_n-K_j\|_{L^p(\Omega;\fH^{\otimes j}\otimes V)}
\le
\|D^jG_n-D^jG\|_{L^p(\Omega;\fH^{\otimes j}\otimes V)}
\longrightarrow0,\q 1\le j\le k.
\eeq

For every real separable Hilbert space \(V\), the Malliavin derivative
\[
D:\dbD^{1,p}(V)
  \longrightarrow L^p(\Omega;\fH\otimes V)
\]
is the closed extension of the derivative initially defined on smooth
cylindrical \(V\)-valued random variables; see
\cite[Proposition~1.2.1 and Remark~2]{Nualart06}.
Applying closedness successively to
\(H_n,DH_n,\cdots,D^{k-1}H_n\), we obtain
\(H\in\dbD^{k,p}(V)\) and
\beq
D^jH=K_j
=(P^{\otimes j}\otimes I_V)
  \dbE[D^jG\,|\,\cG_P],
\qquad 1\le j\le k.
\eeq
This proves \eqref{eq:conditional}.
\end{proof}

As two applications of Lemma~\ref{lem:conditional}, we obtain the
following consequences for conditioning on the Brownian filtration and
on the finite family of Gaussian grid coordinates.

\begin{corollary}\label{cor:cutoff}
Let \(G\in\dbD^{k,p}(V)\), where \(k\ge1\) and \(2\le p<\infty\).

\begin{enumerate}
\item[\rm(1)]
For \(t\in[0,T]\), define
\(
P_t h=\ind_{[0,t]}h.
\)
Then
\(
\cG_{P_t}=\cF_t
\)
and
\bel{eq:condD}
D^k_{\mathbf a}\dbE[G\,|\,\cF_t]
=
\ind_{\{\theta_*(\mathbf a)\le t\}}
\dbE[D^k_{\mathbf a}G\,|\,\cF_t].
\ee
Consequently, if \(G\) is \(\cF_t\)-measurable, then
\(
D^k_{\mathbf a}G=0 \,\,\ae
\)
for \(\theta_*(\mathbf a)>t\).

\item[\rm(2)]
Let \(P_N\) be the orthogonal projection onto $\Span\{h_{i,\ell}\,:\,1\leq i\leq N,\, 1\leq \ell\leq d\}$, and set
\(
\cG_N
=\sigma(\{Z_{i,\ell}:
1\le i\le N,\ 1\le\ell\le d\}\cup \cN),
\)
where $h_{i,\ell}$ and $Z_{i,\ell}$ are defined in \eqref{eq:coordinates}. Then
\(
\cG_{P_N}=\cG_N
\)
and, for every \(1\le j\le k\),
\bel{eq:condPN}
D^j\dbE[G\,|\,\cG_N]
=
(P_N^{\otimes j}\otimes I_V)
\dbE[D^jG\,|\,\cG_N].
\ee
Moreover, at every grid node \(t_m\),
\bel{eq:grid-projections-commute}
P_NP_{t_m}=P_{t_m}P_N=:P_{N,m},
\ee
where \(P_{N,m}\) is the orthogonal projection onto
\(
\Span
\{h_{i,\ell}:1\le i\le m,\ 1\le\ell\le d\}.
\)
Consequently,
\bel{eq:grid-sigma-algebra}
\cG_{P_{N,m}}
=
\sigma(\{Z_{i,\ell}:
1\le i\le m,\ 1\le\ell\le d\}\cup \cN).
\ee
\end{enumerate}
\end{corollary}

\begin{proof}
{\bf (1)}
Since the range of \(P_t\) contains
\(\ind_{[0,s]}e_\ell\) for every \(s\le t\) and
\(1\le\ell\le d\), and
\(
\dbW(\ind_{[0,s]}e_\ell)=W^\ell(s),
\)
it follows that
\(
\cF_t\subset\cG_{P_t}.
\)
Conversely, let \(h\in\fH\). Since \(P_th\in
L^2(0,t;\dbR^d)\), there exists a sequence of step functions
\((h_n)_{n\ge1}\), each supported in \([0,t]\), such that
\(
h_n\longrightarrow P_th
\) in $\fH$.
Each \(\dbW(h_n)\) is a finite linear combination of Brownian
increments over subintervals of \([0,t]\), and is therefore
\(\cF_t\)-measurable. By the isometry of the isonormal Gaussian
process,
\(
\dbE\big[\bigl|\dbW(h_n)-\dbW(P_th)\bigr|^2\big]
=
\|h_n-P_th\|_{\fH}^2
\longrightarrow0.
\)
After passing to a subsequence, we have
\[
\dbW(h_n)\longrightarrow\dbW(P_th)
\qquad\mathbb P\text{-a.s.}
\]
Since \(\cF_t\) is complete, it follows that
\(\dbW(P_th)\) is \(\cF_t\)-measurable. Hence
\(\cG_{P_t}\subset\cF_t\), and therefore
\(
\cG_{P_t}=\cF_t.
\)

In the kernel representation, \(P_t^{\otimes k}\) acts by multiplication
with
\(
\prod_{q=1}^k\ind_{\{\theta_q\le t\}}
=
\ind_{\{\theta_*(\mathbf a)\le t\}}.
\)
Equation~\eqref{eq:condD} therefore follows from
Lemma~\ref{lem:conditional}. If \(G\) is \(\cF_t\)-measurable, then
\(\dbE[G\,|\,\cF_t]=G\), which gives the asserted vanishing property.

\ms
{\bf (2)} Since
\(
\operatorname{Ran}(P_N)
=
\operatorname{span}
\{h_{i,\ell}:
1\le i\le N,\ 1\le\ell\le d\},
\)
every random variable \(\dbW(P_Nh)\) is a finite linear combination of
the coordinates \(Z_{i,\ell}\). Conversely, the fact \(P_Nh_{i,\ell}=h_{i,\ell}\) leads to
\(
Z_{i,\ell}
=\dbW(h_{i,\ell})
=\dbW(P_Nh_{i,\ell}).
\)
Thus
\(\cG_{P_N}=\cG_N\), and \eqref{eq:condPN} follows directly from
Lemma~\ref{lem:conditional}. 

Finally, since \(t_m\) is a grid node, multiplication by
\(\ind_{[0,t_m]}\) preserves the span of the grid basis and removes
exactly the functions \(h_{i,\ell}\) with \(i>m\). Hence
\(
P_NP_{t_m}=P_{t_m}P_N=P_{N,m},
\)
and the characterization \eqref{eq:grid-sigma-algebra} follows by the
same argument used to identify \(\cG_{P_N}\).
\end{proof}


The following proposition expresses the Malliavin derivatives
of the Clark--Ocone integrand in terms of derivatives of \(G\)
of one higher order and gives corresponding \(L^p\) bounds
uniform in time and in the Malliavin derivative parameters.

\begin{proposition}
\label{prop:CO}
If \(G\in\dbD^{1,2}(E)\), its martingale representation is
\bel{eq:CO}
G=\dbE [G]+\int_0^T Z(t)\rd W(t),\qquad
 Z^{:\ell}(t)=\dbE[D_t^\ell G\,|\,\cF_t],\quad 1\le\ell\le d .
\ee
If \(G\in\dbD^{k+1,2}(E)\) for \(k\ge1\), then \(Z\in L^2(0,T;\dbD^{k,2}(E_d))\) and
\bel{eq:COhigh}
D^k_{\mathbf a}Z^{:\ell}(t)
=\ind_{\{\theta_*(\mathbf a)\le t\}}\,
  \dbE[D^{k+1}_{(\mathbf a,(t,\ell))}G\,|\,\cF_t].
\ee
Furthermore, let \(k\ge0\) and \(2\le p<\infty\).
Suppose that \(G\in\dbD^{k+1,2}(E)\) satisfies
\[
\esssup_{\mathbf b\in J^{k+1}}
\|D^{k+1}_{\mathbf b}G\|_{L^p(\Omega;E)}
<\infty.
\]
Then
\bel{eq:COmoment}
\esssup_{(t,\mathbf a)\in[0,T]\times J^k}
\|D^k_{\mathbf a}Z(t)\|_{L^p(\Omega;E_d)}
\le
\sqrt d\,
\esssup_{\mathbf b\in J^{k+1}}
\|D^{k+1}_{\mathbf b}G\|_{L^p(\Omega;E)}.
\ee
\end{proposition}

\begin{proof}
The Clark--Ocone formula \cite[Proposition 1.3.14]{Nualart06} applied to each component of \(G\) gives \eqref{eq:CO}. Note that the stochastic integral uses the predictable square-integrable representative.

Now suppose that \(G\in\dbD^{k+1,2}(E)\). By Fubini's theorem, for
almost every \((t,\ell)\),
\(
D_t^\ell G\in\dbD^{k,2}(E),
\)
and, for every \(1\le j\le k\),
\bel{eq:slice-derivative}
D^j_{\mathbf a}(D_t^\ell G)
=
D^{j+1}_{(\mathbf a,(t,\ell))}G
\ee
for almost every \(\mathbf a\). 
Applying Corollary~\ref{cor:cutoff}\textup{(1)} to the random variable
\(D_t^\ell G\) gives
\[
\begin{aligned}
D^k_{\mathbf a}Z^{:\ell}(t)
=
D^k_{\mathbf a}
\dbE[D_t^\ell G\,|\,\cF_t]
=
\ind_{\{\theta_*(\mathbf a)\le t\}}
\dbE\!\left[
D^k_{\mathbf a}(D_t^\ell G)
\,|\,\cF_t
\right].
\end{aligned}
\]
Using \eqref{eq:slice-derivative}, we obtain \eqref{eq:COhigh}.
It remains to verify the asserted integrability of \(Z\).
For \(0\le j\le k\), conditional Jensen's inequality and the preceding formula yield
\[
\|Z\|_{L^2(0,T;\dbD^{k,2}(E_d))}^{2}
\le
\sum_{j=0}^{k}
\dbE\big[\bigl\|D^{j+1}G\bigr\|_{\fH^{\otimes(j+1)}\otimes E}^{2}\big]
\le
\|G\|_{\dbD^{k+1,2}(E)}^{2}.
\]
Consequently,
\(
Z\in L^2(0,T;\dbD^{k,2}(E_d)).
\)

For the assertion \eqref{eq:COmoment}, from \eqref{eq:COhigh} and the \(L^p\)-contractivity of conditional expectation,
\begin{align*}
\|D^k_{\mathbf a}Z^{:\ell}(t)\|_{L^p(\Omega;E)}
&\le
\ind_{\{\theta_*(\mathbf a)\le t\}}
\big\|
D^{k+1}_{(\mathbf a,(t,\ell))}G
\big\|_{L^p(\Omega;E)}
\le \esssup_{\mathbf b\in J^{k+1}}
\|D^{k+1}_{\mathbf b}G\|_{L^p(\Omega;E)}
\end{align*}
for $k\geq 1$ and almost every \((t,\mathbf a)\). For \(k=0\), the same conclusion follows directly from \eqref{eq:CO}.
Finally, Minkowski's inequality in \(L^{p/2}(\Omega)\) gives
\begin{align*}
&\|D^k_{\mathbf a}Z(t)\|_{L^p(\Omega;E_d)}^2
=
\Big\|
\sum_{\ell=1}^d
\|D^k_{\mathbf a}Z^{:\ell}(t)\|_E^2
\Big\|_{L^{p/2}(\Omega)}\\
&\q\le
\sum_{\ell=1}^d
\|D^k_{\mathbf a}Z^{:\ell}(t)\|_{L^p(\Omega;E)}^2
\le d\,\esssup_{\mathbf b\in J^{k+1}}
\|D^{k+1}_{\mathbf b}G\|_{L^p(\Omega;E)}^2.
\end{align*}
That proves \eqref{eq:COmoment}.
\end{proof}

\subsection{Chain rules and closedness}
This subsection collects the chain rules and closedness properties of the Malliavin derivative used below.
We first show that higher integrability of a random variable and its Malliavin derivatives implies membership in the corresponding Sobolev space.
We then discuss higher-order chain rules and passage to limits in Malliavin Sobolev spaces.

The following lemma allows us to upgrade \(\dbD^{k,2}(V)\)-regularity to \(\dbD^{k,p}(V)\)-regularity once the required \(L^p\) bounds have been established.

\begin{lemma}\label{lem:graph-p}
Let \(k\ge1\) and \(2\le p<\infty\). Suppose that
\(X\in\dbD^{k,2}(V)\) and
\[
D^jX\in
L^p(\Omega;\fH^{\otimes j}\otimes V),
\qquad 0\le j\le k,
\]
where \(D^0X=X\). Then \(X\in\dbD^{k,p}(V)\).
\end{lemma}

\begin{proof}
For \(p=2\), the assertion is immediate. Let \(p>2\). The result
follows from \cite[Proposition~1.5.5]{Nualart06}, applied with
\(\alpha=2\). That proposition is stated for scalar random variables.
For finite-dimensional \(V\), the \(V\)-valued assertion follows by
applying it componentwise.

For a general separable Hilbert space \(V\), let
\(\{v_i\}_{i\ge1}\) be an orthonormal basis of \(V\),
and let \(Q_L\) be the orthogonal projection onto
\(
V_L:=\Span\{v_1,\ldots,v_L\}.
\)
Set \(X_L=Q_LX\). Since \(Q_L\) is a deterministic
bounded linear operator, we have
\[
D^jX_L
=
(I_{\fH^{\otimes j}}\otimes Q_L)D^jX,
\qquad 1\le j\le k.
\]
The finite-dimensional result yields
\(
X_L\in\dbD^{k,p}(V_L)
\subset\dbD^{k,p}(V).
\)
By the strong convergence of \(Q_L\) to \(I_V\),
the contractivity of \(Q_L\), and the dominated
convergence theorem, we find that
\beq
&X_L\to X
\quad\text{in }L^p(\Omega;V),\\
\mbox{and}\q&
D^jX_L\to D^jX
\quad\text{in }
L^p(\Omega;\fH^{\otimes j}\otimes V),
\qquad 1\le j\le k.
\eeq
The closedness of the Malliavin derivative graph
then implies that \(X\in\dbD^{k,p}(V)\).
\end{proof}

We next state the higher-order chain rule.
We first introduce the partition notation used below;
see \cite{Nguyen-Nualart-Sanz90}. Let \(\cP_k\) denote the set of all partitions of \(\{1,\cdots,k\}\). For \(\pi\in\cP_k\), we write \(|\pi|\) for the number of blocks of \(\pi\).
Given
\(
\mathbf a=(a_1,\cdots,a_k)\in J^k
\)
and a block
\(
A=\{i_1<\cdots<i_r\}\subseteq\{1,\cdots,k\},
\)
we set $|A|=r$,
\(
\mathbf a_A=(a_{i_1},\cdots,a_{i_r})
\)
and use the notation
\(
D^{|A|}_{\mathbf a_A}X
=
D_{a_{i_1}}\cdots D_{a_{i_r}}X.
\)
Thus, if
\(
\pi=\{A_1,\cdots,A_m\}\in\cP_k,\)
with \( m=|\pi|,
\)
then the term associated with \(\pi\) in the higher-order chain rule has the form
\[
\partial^m g(X)
\big[
D^{|A_1|}_{\mathbf a_{A_1}}X,\cdots,
D^{|A_m|}_{\mathbf a_{A_m}}X
\big].
\]
Here \(m=|\pi|\) determines the order of the Fr\'echet derivative of the outer map \(g\). 
Since \(\partial^m g(X)\) is a symmetric \(m\)-linear map, the ordering of the blocks \(A_1,\cdots,A_m\) is immaterial. 
Accordingly, we use the abbreviated notation
\[
\partial^{|\pi|}g(X)
\bigl[D^{|A|}_{\mathbf a_A}X:\, A\in\pi\bigr].
\]

With this notation, the Malliavin version of the Fa\`a di Bruno formula takes the following form; see \cite[Proposition 1.1]{Nguyen-Nualart-Sanz90}.

\begin{lemma}\label{lem:FDB}
Fix \(k\ge1\) and \(2\le p<\infty\). Let \(g:\cU\to E\) be of class
\(C^k\), with bounded Fr\'echet derivatives of orders \(1,\cdots,k\),
and let
\(
X\in\dbD^{k,kp}(\cU).
\)
Then \(g(X)\in\dbD^{k,p}(E)\), and, for almost every
\(\mathbf a\in J^k\),
\bel{eq:FDB}
D^k_{\mathbf a}g(X)
=
\sum_{\pi\in\cP_k}
\partial^{|\pi|}g(X)
\bigl[D^{|A|}_{\mathbf a_A}X:\, A\in\pi\bigr].
\ee
Moreover, the following pointwise estimate holds:
\bel{eq:FDB-norm}
\|D^k g(X)\|_{\fH^{\otimes k}\otimes E}
\le
\sum_{\pi\in\cP_k}
\sup_{u\in\cU}
\|\partial^{|\pi|}g(u)\|_{\mathrm{op}}
\prod_{A\in\pi}
\|D^{|A|}X\|_{\fH^{\otimes |A|}\otimes\cU},
\qquad \as
\ee
\end{lemma}

The following lemma shows that a strong \(L^2\) limit inherits Malliavin differentiability and the uniform derivative bounds of the approximating sequence.

\begin{lemma}\label{lem:weakclose}
Let \(V\) be a separable Hilbert space, let \(r\ge1\), and suppose that
\(
\{G_i\}_{i\ge1}
\subset L^2(0,T;\dbD^{r,2}(V)).
\)
Assume that
\(
G_i\longrightarrow G\)
strongly in 
\(L^2(\Omega\times(0,T);V)
\)
and that, for every \(1\le j\le r\), there exist \(2\le p_j<\infty\) and \(C_j<\infty\) such that
\beq
\sup_{i\ge1}
\|D^jG_i\|_
 {L^{p_j}(\Omega\times(0,T);
 \fH^{\otimes j}\otimes V)}
\le C_j.
\eeq
Then
\(
G\in L^2(0,T;\dbD^{r,2}(V))
\)
and
\bel{w1207e1}
\|D^jG\|_
 {L^{p_j}(\Omega\times(0,T);
 \fH^{\otimes j}\otimes V)}
\le C_j,
\qquad 1\le j\le r.
\ee
The same conclusion holds for random variables when the process time variable is omitted.
\end{lemma}

\begin{proof}
Since \(1<p_j<\infty\), the spaces
\(
L^{p_j}(\Omega\times(0,T);
\fH^{\otimes j}\otimes V)
\)
are reflexive. Hence, by the assumed bounds and a diagonal
subsequence argument, there exist a subsequence, still denoted by
\(\{G_i\}\), and elements
\(
K_j\in
L^{p_j}(\Omega\times(0,T);
\fH^{\otimes j}\otimes V),\)
for \(1\le j\le r,
\)
such that
\bel{eq:weakclose-weak}
D^jG_i\rightharpoonup K_j
\quad\text{weakly in }
L^{p_j}(\Omega\times(0,T);
\fH^{\otimes j}\otimes V).
\ee

Since \(p_j\ge2\), we have the continuous embedding
\(
L^{p_j}(\Omega\times(0,T))
\hookrightarrow
L^2(\Omega\times(0,T)).
\)
Moreover, \eqref{eq:weakclose-weak} also implies weak convergence in
the corresponding \(L^2\)-space. Indeed, if
\(p_j'=p_j/(p_j-1)\le2\), then
\(
L^2(\Omega\times(0,T))
\hookrightarrow
L^{p_j'}(\Omega\times(0,T)).
\)
Thus every \(L^2\) test function is admissible in the weak
\(L^{p_j}\) convergence.

Set \(K_0=G\), and use the convention \(D^0G_i=G_i\).
For every \(1\le j\le r\), the preceding convergences give
\[
D^{j-1}G_i\rightharpoonup K_{j-1}
\quad\text{and}\quad
D^jG_i\rightharpoonup K_j
\]
weakly in the corresponding \(L^2\)-spaces. For \(j=1\), the first
convergence follows from the assumed strong convergence
\(G_i\to G\).

The Hilbert-valued Malliavin derivative is a closed linear operator. Its graph is therefore a closed linear subspace and hence weakly closed.
Since
\(
\bigl(D^{j-1}G_i,D^jG_i\bigr)
\)
belongs to this graph, its weak limit
\(
(K_{j-1},K_j)
\)
also belongs to the graph. Consequently,
\[
K_{j-1}\in
L^2\bigl(0,T;
\dbD^{1,2}(\fH^{\otimes(j-1)}\otimes V)\bigr),
\qquad
DK_{j-1}=K_j.
\]
Applying this argument successively for \(j=1,\cdots,r\) yields
\[
G\in L^2(0,T;\dbD^{r,2}(V)),
\qquad
D^jG=K_j,
\qquad 1\le j\le r.
\]

Finally, weak lower semicontinuity of the norm in \(L^{p_j}(\Omega\times(0,T);
\fH^{\otimes j}\otimes V)\) and \eqref{eq:weakclose-weak} give
\[
\begin{aligned}
\|D^jG\|_
 {L^{p_j}(\Omega\times(0,T);
 \fH^{\otimes j}\otimes V)}
\le
\liminf_{i\to\infty}
\|D^jG_i\|_
 {L^{p_j}(\Omega\times(0,T);
 \fH^{\otimes j}\otimes V)}
\le C_j.
\end{aligned}
\]
This proves the assertion \rf{w1207e1}. The random-variable version follows from
the same argument after omitting the integration over \((0,T)\).
\end{proof}

\subsection{Weighted estimates for linear BSDEs}\label{sec:linear}

For a deterministic \(t_0\in[0,T]\), terminal value \(\eta\) and driver \(g\),
consider
\bel{eq:lin}
\left\{
\bal
&\mathrm{d} u(t)=g(t)\rd t+v(t)\rd W(t),\qquad t\in [t_0,T],\\ 
&u(T)=\eta.
\eal
\right.
\ee

The following lemma can be obtained by adapting the arguments in \cite[Proposition~2.1 and Section~5.1]{ElKaroui-Peng-Quenez97} to the exponentially weighted setting.

\begin{lemma}\label{lem:linear}
Let \(2\le p<\infty\), \(\eta\in L^p_{\cF_T}(\Omega;E)\), and let \(g\)
be progressively measurable with \(\|g\|_{L^{p}_\dbF(\Omega;L^1(t_0,T;E))}<\infty\).
Then, BSDE \eqref{eq:lin} has a unique adapted solution in
\(L^p_\dbF(\Omega;C([t_0,T];E))\times L^{p}_\dbF(\Omega;L^2(t_0,T;E_d))\), and there exists a constant \(C_p\) independent of \(t_0,\beta\) such that
\bel{eq:lin1}
\|u\|_{L^{\b,p}_\dbF(\Omega;C([t_0,T];E))}+\|v\|_{L^{\beta, p}_\dbF(\Omega;L^2(t_0,T;E_d))}
 \le C_p\bigl(e^{\beta T}\|\eta\|_{L^p_{\cF_T}(\Omega;E)}
                +\|g\|_{L^{\beta, p}_\dbF(\Omega;L^1(t_0,T;E))}\bigr).
\ee
Furthermore, if \(\eta=0\), \(\beta>0\), and \(\|g\|_{L^{\beta, p}_\dbF(\Omega;L^2(t_0,T;E))}<\infty\),
then
\bel{eq:lin2}
\|u\|_{L^{\b,p}_\dbF(\Omega;C([t_0,T];E))}+\|v\|_{L^{\beta, p}_\dbF(\Omega;L^2(t_0,T;E_d))}
 \le C_p\beta^{-1/2}\|g\|_{L^{\beta, p}_\dbF(\Omega;L^2(t_0,T;E))}.
\ee
\end{lemma}

\begin{corollary}\label{cor:Picard}
Let \(2\le p<\infty\), \(\eta\in L^p_{\cF_T}(\Omega;E)\), and let
\(
h:\Omega\times[t_0,T]\times E\times E_d\longrightarrow E
\)
be progressively measurable and globally Lipschitz in its last two
variables: for some \(L>0\),
\[
|h(t,u_1,v_1)-h(t,u_2,v_2)|_E
\le
L\bigl(|u_1-u_2|_E+|v_1-v_2|_F\bigr).
\]
Assume also that
\(
h(\cdot,0,0)\in L^{p}_\dbF(\Omega;L^1(t_0,T;E)).
\)
For any \(U=(u,v)\) with \(u\in L^{\b,p}_\dbF(\Omega;C([t_0,T];E))\), \( v\in L^{\beta, p}_\dbF(\Omega;L^2(t_0,T;E_d))\), define
\(\mathcal TU=(y,z)\) to be the solution of
\beq
\left\{
\bal
&\mathrm{d}y(t)=h(t,u(t),v(t))\rd t+z(t)\rd W(t),
   \qquad t\in[t_0,T],\\
&y(T)=\eta.
\eal
\right.
\eeq
Then, for every \(\beta>0\),
\bel{eq:contraction}
\bal
&\|\mathcal TU-\mathcal T\widetilde U\|_
 {L^{\b,p}_\dbF(\Omega;C([t_0,T];E))\times L^{\beta, p}_\dbF(\Omega;L^2(t_0,T;E_d))}\\
&\le
\frac{C_pL(\sqrt{T-t_0}+1)}{\sqrt\beta}
\|U-\widetilde U\|_
 {L^{\b,p}_\dbF(\Omega;C([t_0,T];E))\times L^{\beta, p}_\dbF(\Omega;L^2(t_0,T;E_d))}.
\eal
\ee
%
Furthermore, let \((h_i,\eta_i)\), \(i=1,2\), satisfy the preceding
assumptions with the same Lipschitz bound \(L\), let
\(U_i=(u_i,v_i)\) be the corresponding fixed points, and choose \(\beta>0\) such that
\bel{eq:beta-choice}
\frac{C_pL(\sqrt T+1)}{\sqrt\beta}\le\frac12.
\ee 
Then
\bel{eq:datastability}
\begin{aligned}
&\|U_1-U_2\|_
 {L^{\b,p}_\dbF(\Omega;C([t_0,T];E))\times L^{\beta, p}_\dbF(\Omega;L^2(t_0,T;E_d))}\\
&\le
2C_p e^{\beta T}
\Big[
\|\eta_1-\eta_2\|_{L^p_{\cF_T}(\Omega;E)}
+
\Big\|
\int_{t_0}^T
\bigl|
h_1(t,u_2(t),v_2(t))
-h_2(t,u_2(t),v_2(t))
\bigr|_E\rd t
\Big\|_{L^p(\Omega)}
\Big].
\end{aligned}
\ee
All constants are uniform with respect to the deterministic starting
time \(t_0\in[0,T]\).
\end{corollary}

\begin{proof}
For given \(U=(u,v)\) and \(\widetilde U=(\widetilde u,\widetilde v)\),
the difference
\(
\mathcal TU-\mathcal T\widetilde U
\)
has zero terminal value and driver
\(
h(t,u(t),v(t))-h(t,\widetilde u(t),\widetilde v(t)).
\)
The Lipschitz condition implies that
\[
\begin{aligned}
&\|h(\cdot,u,v)-h(\cdot,\widetilde u,\widetilde v)\|_
 {L^{\beta, p}_\dbF(\Omega;L^2(t_0,T;E))}\\
&\le
L\big[
\sqrt{T-t_0}\,
\|u-\widetilde u\|_{L^{\b,p}_\dbF(\Omega;C([t_0,T];E))}
+
\|v-\widetilde v\|_{L^{\beta, p}_\dbF(\Omega;L^2(t_0,T;E_d))}
\big].
\end{aligned}
\]
Hence \eqref{eq:lin2} yields \eqref{eq:contraction}. 

For the stability estimate, fix \(\beta\) satisfying \eqref{eq:beta-choice}, and let \(\mathcal T_i\) be the map associated with \((h_i,\eta_i)\). Since \(U_i=\mathcal T_iU_i\), by setting $\|\cd\|_{\dbS_\beta^p\times\dbH_\beta^p}=\|\cd\|_{L^{\b,p}_\dbF(\Omega;C([t_0,T];E))\times L^{\beta, p}_\dbF(\Omega;L^2(t_0,T;E_d))}$,
\[
\begin{aligned}
\|U_1-U_2\|_
{\dbS_\beta^p\times\dbH_\beta^p}
&\le
\|\mathcal T_1U_1-\mathcal T_1U_2\|_
{\dbS_\beta^p\times\dbH_\beta^p}
+
\|\mathcal T_1U_2-\mathcal T_2U_2\|_
{\dbS_\beta^p\times\dbH_\beta^p}\\
&\le
\frac12\|U_1-U_2\|_
{\dbS_\beta^p\times\dbH_\beta^p}
+
\|\mathcal T_1U_2-\mathcal T_2U_2\|_
{\dbS_\beta^p\times\dbH_\beta^p}.
\end{aligned}
\]
Applying \eqref{eq:lin1} to the last difference gives
\[
\begin{aligned}
&\|\mathcal T_1U_2-\mathcal T_2U_2\|_
{\dbS_\beta^p\times\dbH_\beta^p}\\
&\le
C_p e^{\beta T}
\Big[
\|\eta_1-\eta_2\|_{L^p_{\cF_T}(\Omega;E)}
+
\Big\|
\int_{t_0}^T
|h_1(t,U_2(t))-h_2(t,U_2(t))|_E\rd t
\Big\|_{L^p(\Omega;\dbR)}
\Big],
\end{aligned}
\]
where we used
\(
\|q\|_{L^{\beta, p}_\dbF(\Omega;L^1(t_0,T;E))}
\le
e^{\beta T}
\big\|\int_{t_0}^T|q(t)|_E\rd t\big\|_{L^p(\Omega)}.
\)
Absorbing the first term on the right-hand side of the preceding contraction estimate into its left-hand side yields \eqref{eq:datastability}.
This completes the proof.
\end{proof}

\section{Error estimate for the finite transposition method}\label{sec:smooth}

\subsection{Differentiated Picard iterates and uniform bounds}\label{sec:picard}

In this subsection, we construct smooth approximations
\(\xi_\nu\) and \(f_\nu\) of the terminal value and the generator,
with bounds up to order \(r\) that are independent of \(\nu\).
These approximations allow us to apply Malliavin differentiation up to order \(r\) to each Picard iteration equation. 
We then derive the corresponding Malliavin
derivative equations and establish bounds up to order \(r\)
that are uniform in both the approximation and iteration indices.

\begin{lemma}
\label{lem:terminalapprox}
Assume that \(\Xrq\) holds. Then there exists a sequence \(\{\xi_\nu\}_{\nu\ge1}\) of smooth cylindrical \(E\)-valued random variables such that
\(
\xi_\nu\longrightarrow\xi\)
in \(L^q(\Omega;E)
\)
and
\bel{eq:smooth-xi}
\|\xi_\nu\|_{L^q(\Omega;E)}
+
\sum_{j=1}^r
\esssup_{\mathbf a\in J^j}
\|D^j_{\mathbf a}\xi_\nu\|_{L^q(\Omega;E)}
\le K+1.
\ee
Moreover, for every fixed \(\nu\geq 1\) and every \(j\ge 0\),
\(
D^j\xi_\nu\in L^\infty(\Omega\times J^j;E),
\)
where the \(L^\infty\)-bound may depend on \(\nu\) and \(j\).
\end{lemma}

The proof is deferred to Appendix \ref{pf_lem:terminalapprox}.

\begin{lemma}
\label{prop:generatorapprox}
Assume that \(\Fr\) holds. Then there exists a sequence
\(\{f_\nu\}_{\nu\ge1}\) of deterministic Borel functions
\(f_\nu:[0,T]\times\cU\to E\), each smooth with respect to \(u\),
with all derivatives \(\partial_u^j f_\nu\), \(j\ge1\),
jointly measurable in \((t,u)\), such that
\bel{eq:smooth-f}
\begin{aligned}
\varepsilon_\nu\deq\sup_{t,u}|f_\nu(t,u)-f(t,u)|_E\longrightarrow0,\q
\sup_{t,u}\|\partial_u^j f_\nu(t,u)\|_{\mathrm{op}}
\le L_j,\qquad 1\le j\le r.
\end{aligned}
\ee
Moreover,
\[
\sup_{t,\nu}|f_\nu(t,0)|_E\le L_0+L_1,
\]
and, for each fixed \(\nu\), every state derivative of order
\(j>r\) is bounded uniformly in \(t,u\).
\end{lemma}

\begin{proof}
Choose a nonnegative \(\rho\in C_c^\infty(\cU)\), supported in
the unit ball, with integral one. Set
\[
\rho_\nu(z)=b_\nu^{-m}\rho(z/b_\nu),
\qquad
f_\nu(t,u)=\int_{\cU}f(t,u-z)\rho_\nu(z)\rd z,
\]
where \(m=\dim\cU\) and \(0<b_\nu\le1\), \(b_\nu\downarrow0\).
The Lipschitz bound in \(\Fr\) gives
\[
\varepsilon_\nu
\le L_1\int_{\cU}|z|_{\cU}\rho_\nu(z)\rd z
\le L_1b_\nu\longrightarrow0.
\]
For \(1\le j\le r\),
\(
\partial_u^j f_\nu=(\partial_u^j f)*\rho_\nu,
\)
then nonnegativity and unit mass of \(\rho_\nu\) give the bounds
in \eqref{eq:smooth-f}. Higher-order derivatives are bounded
by differentiating the kernel in
\((\partial_u f)*\rho_\nu\), since \(\partial_u f\) is uniformly
bounded and every derivative of \(\rho_\nu\) is integrable.
Finally,
\[
|f_\nu(t,0)|_E
\le |f(t,0)|_E+\varepsilon_\nu
\le L_0+L_1.
\]
Smoothness and joint measurability follow from the convolution
construction.
\end{proof}

With these smooth approximations, we now introduce the Picard
iterates and choose the integrability exponents and exponential
weight needed for the derivative estimates.
For \(1\le k\le r\), put \(s_k=q/k!\). Thus
\bel{eq:exponents}
 s_1=q,\qquad s_k=s_{k-1}/k\ (k\ge2),\qquad s_r>2r .
\ee
Choose one \(\beta\ge1\) such that the constant $\frac{C_pL(\sqrt{T}+1)}{\sqrt\beta}$ in \eqref{eq:contraction} with \(L=L_1\)
is at most \(1/2\) for \(p=2,s_1,\cdots,s_r\).
By Lemma~\ref{prop:generatorapprox} this choice works for every
\(f_\nu\) and for \(f\).
Set 
\bel{eq:Xi-m}
U^{\nu,m}=(y^{\nu,m},Y^{\nu,m}),\q
F^{\nu,m}(t)=f_\nu(t,U^{\nu,m}(t)),\q
\Xi^{\nu,m}=\xi_\nu-\int_0^T F^{\nu,m}(t)\rd t,
\ee 
where $(y^{\nu,0},Y^{\nu,0})=0$, and $(y^{\nu,m+1},Y^{\nu,m+1})$ are the adapted solution to
\bel{eq:picard}
\left\{
\bal
&\mathrm{d}y^{\nu,m+1}(t)=F^{\nu,m}(t)\rd t+Y^{\nu,m+1}(t)\rd W(t),
   \qquad t\in[0,T],\\
&y^{\nu,m+1}(T)=\xi_\nu.
\eal
\right.
\ee

The following lemma establishes Malliavin differentiability
of every order for each fixed Picard iterate.

\begin{lemma}\label{lem:picard-derivative}
Assume \(\Fr\) and \(\Xrq\). Let \(\xi_\nu\) and \(f_\nu\)
be the approximations constructed in
Lemmas~\ref{lem:terminalapprox} and \ref{prop:generatorapprox}, respectively, and let
\(U^{\nu,m}\), \(F^{\nu,m}\), and \(\Xi^{\nu,m}\) be defined by
\eqref{eq:Xi-m}--\eqref{eq:picard}.
Then, for any $m\geq 0$,
\bel{w1206e1}
\bal
y^{\nu,m+1}(t)
&=
\dbE[\Xi^{\nu,m}\,|\,\cF_t]
+\int_0^t F^{\nu,m}(s)\rd s,\\
(Y^{\nu,m+1})^{:\ell}(t)
&=
\dbE[D_t^\ell\Xi^{\nu,m}\,|\,\cF_t],
\qquad 1\le\ell\le d.
\eal
\ee
Furthermore, for every fixed \(\nu,m\), every integer \(k\ge0\), and
every \(2\le p<\infty\),
\[
\esssup_{t\in(0,T),\,\mathbf a\in J^k}
\big(
\|D^k_{\mathbf a}U^{\nu,m}(t)\|_{L^p(\Omega;\cU)}
+
\|D^k_{\mathbf a}F^{\nu,m}(t)\|_{L^p(\Omega;E)}
\big)
<\infty.
\]
The bounds may depend on \(\nu,m,k,p\).
For \(k\ge1\) and almost every \(\mathbf a\in J^k\), the pair 
\(
(u(t),v(t))
=
\bigl(
D^k_{\mathbf a}y^{\nu,m+1}(t),
D^k_{\mathbf a}Y^{\nu,m+1}(t)
\bigr)
\)
solves
\bel{eq:diff-picard}
\left\{
\bal
&\mathrm{d}u(t)=D^k_{\mathbf a}F^{\nu,m}(t)\rd t
+v(t)\rd W(t),
   \qquad t\in[\theta_*(\mathbf a),T],\\
&u(T)=D^k_{\mathbf a}\xi_\nu.
\eal
\right.
\ee
Moreover,
\[
D^k_{\mathbf a}y^{\nu,m+1}(t)=0,
\qquad
D^k_{\mathbf a}Y^{\nu,m+1}(t)=0
\]
for \((\dbP\otimes\mathrm{d}t)\)-almost every
\((\omega,t)\in\Omega\times(0,\theta_*(\mathbf a))\).
\end{lemma}

The proof follows the induction argument in
\cite[Lemma~4.10 and Appendix~A.2]{Briand-Labart14}
and the differentiation of Picard iterates in
\cite[Proposition~5.3]{ElKaroui-Peng-Quenez97}.
It is provided in Appendix \ref{pf-lem:picard-derivative}, including the details needed
to obtain bounds uniform in time and in the Malliavin derivative
parameters for the present vector-valued setting.

\ms
To establish derivative bounds uniform in \(\nu\) and \(m\),
we introduce quantities measuring the derivatives of the Picard
iterates and of the associated random variables \(\Xi^{\nu,m}\).
Define for \(1\le k\le r\)
\begin{align}
 A_{k,m}^\nu&=
 \esssup_{\mathbf a\in J^k}\big(
  \|D^k_{\mathbf a}y^{\nu,m}\|_{L^{\b,s_k}_\dbF(\Omega;C([\theta_*(\mathbf a),T];E))}
 +\|D^k_{\mathbf a}Y^{\nu,m}\|_{L^{\beta, s_k}_\dbF(\Omega;L^2(\theta_*(\mathbf a),T;E_d))}
 \big),\label{eq:A}\\
 C_{k,m}^\nu&
=
\esssup_{\mathbf a\in J^k}
\|D^k_{\mathbf a}\Xi^{\nu,m}\|_{L^{s_k}(\Omega;E)}.
 \label{eq:C}
\end{align}
By \eqref{eq:COmoment} and \rf{w1206e1}, for \(1\le k\le r\) and \(m\ge1\),
\bel{eq:point-Y}
\esssup_{(t,\mathbf a)\in(0,T)\times J^{k-1}}
\|D^{k-1}_{\mathbf a}Y^{\nu,m}(t)\|_
 {L^{s_k}(\Omega;E_d)}
\le
\sqrt d\,C^\nu_{k,m-1}.
\ee

The following proposition establishes Malliavin derivative bounds
up to order \(r\) that are uniform in both the smoothing
and Picard iteration indices.

\begin{proposition}\label{prop:uniform}
Assume \(\Fr\), \(\Xrq\), and $q>2r\,r!$.
Let \(s_k=q/k!\), \(1\le k\le r\), and set
\beq
\beta
=
\max\big\{
1,\,
4L_1^2(\sqrt T+1)^2
\max_{p\in\{2,s_1,\cdots,s_r\}}C_p^2
\big\},
\eeq
where \(C_p\) is a common constant for
\eqref{eq:lin1} and \eqref{eq:lin2} in
Lemma~\ref{lem:linear}. Then, for the smoothed Picard iterates defined by
\eqref{eq:Xi-m}--\eqref{eq:picard}, the quantities
\(A_{k,m}^\nu\) and \(C_{k,m}^\nu\), defined in
\eqref{eq:A} and \eqref{eq:C}, satisfy
\bel{eq:uniform}
a_k:=\sup_{\nu\ge1,\,m\ge0}A_{k,m}^\nu<\infty,
\qquad
c_k:=\sup_{\nu\ge1,\,m\ge0}C_{k,m}^\nu<\infty,
\qquad 1\le k\le r.
\ee
The constants \(a_k\) and \(c_k\) depend only on
\(d,n,r,q,T,K,L_0,\cdots,L_r\).
\end{proposition}

\begin{proof} We divide the proof into two steps.

\medskip
\noindent\textbf{Step 1. Estimates for the highest-order linear term.}
Fix \(1\le k\le r\). In the partition formula
\eqref{eq:FDB}, the partition consisting of a single block gives
\bel{eq:top}
D^k_{\mathbf a}F^{\nu,m}(t)
=
\partial_u f_\nu(t,U^{\nu,m}(t))
 [D^k_{\mathbf a}U^{\nu,m}(t)]
+
R^\nu_{k,m,\mathbf a}(t),
\ee
where the remainder is the sum over partitions with at least
two blocks. In particular, \(R^\nu_{1,m,\mathbf a}\equiv 0\).
Set
\[
\mathcal R^\nu_{k,m}
=
\esssup_{\mathbf a\in J^k}
\|R^\nu_{k,m,\mathbf a}\|_{L^{s_k}_\dbF(\Omega;L^1(\theta_*(\mathbf a),T;E)) }.
\]

By the first-order derivative bound on \(f_\nu\),
\[
\begin{aligned}
&\big\|
\partial_u f_\nu(\cdot,U^{\nu,m})
 [D^k_{\mathbf a}U^{\nu,m}]
\big\|_{L^{\beta, s_k}_\dbF(\Omega;L^2(\theta_*(\mathbf a),T;E))}\\
&\le
L_1\big(
\sqrt T\,
\|D^k_{\mathbf a}y^{\nu,m}\|_{L^{\b,s_k}_\dbF(\Omega;C([\theta_*(\mathbf a),T];E))}
+
\|D^k_{\mathbf a}Y^{\nu,m}\|_{L^{\beta, s_k}_\dbF(\Omega;L^2(\theta_*(\mathbf a),T;E_d))}
\big)
\\
&\le
L_1(\sqrt T+1)A^\nu_{k,m}.
\end{aligned}
\]
By linearity, we decompose the solution of
\eqref{eq:diff-picard} into two parts. The first has zero
terminal value and driver
\(
\partial_u f_\nu(t,U^{\nu,m}(t))
[D^k_{\mathbf a}U^{\nu,m}(t)],
\)
whereas the second has terminal value
\(D^k_{\mathbf a}\xi_\nu\) and driver
\(R^\nu_{k,m,\mathbf a}\).
Applying \eqref{eq:lin2} to the first part and
\eqref{eq:lin1} to the second, and then taking the essential
supremum over \(\mathbf a\in J^k\), yields
\[
A^\nu_{k,m+1}
\le
\frac{C_{s_k}L_1(\sqrt T+1)}{\sqrt\beta}
A^\nu_{k,m}
+
C_{s_k}e^{\beta T}
\bigl(K+1+\mathcal R^\nu_{k,m}\bigr).
\]
Here we used \(s_k\le q\), \eqref{eq:smooth-xi}, and
\(
\|R^\nu_{k,m,\mathbf a}\|_{L^{\beta,s_k}_\dbF(\Omega;L^1(\theta_*(\mathbf a),T;E))}
\le
e^{\beta T}
\|R^\nu_{k,m,\mathbf a}\|_{L^{s_k}_\dbF(\Omega;L^1(\theta_*(\mathbf a),T;E))}.
\)
The choice of \(\beta\) ensures that
\(
C_{s_k}L_1(\sqrt T+1)/\sqrt\beta\le1/2.
\)
Consequently,
\bel{eq:rec}
A^\nu_{k,m+1}
\le
C_{s_k}e^{\beta T}
\bigl(K+1+\mathcal R^\nu_{k,m}\bigr)
+\frac12 A^\nu_{k,m}.
\ee

Similarly, differentiating $\Xi^{\nu,m}$ in \eqref{eq:Xi-m} and using \eqref{eq:top}, we have
\bel{eq:C-rec}
C^\nu_{k,m}
\le
K+1+L_1(T+\sqrt T)A^\nu_{k,m}
+\mathcal R^\nu_{k,m}.
\ee
The unweighted norms are bounded by the weighted norms because
\(e^{\beta t}\ge1\).

\medskip
\noindent\textbf{Step 2. Inductive bounds for the remainders and derivative processes.}
For \(k=1\), the remainder vanishes. Since \(A^\nu_{1,0}=0\),
\eqref{eq:rec} gives \(a_1<\infty\), and \eqref{eq:C-rec}
then gives \(c_1<\infty\).

Fix \(2\le k\le r\), and assume that \(a_j,c_j<\infty\)
for \(1\le j<k\). For a partition
\(\pi=\{A_1,\cdots,A_h\}\in\cP_k\) with \(h\ge2\), set
\[
j_i=|A_i|,
\qquad
X_i(t)=D^{j_i}_{\mathbf a_{A_i}}U^{\nu,m}(t).
\]
For this partition, we have
\(
\big|
\partial_u^h f_\nu(t,U^{\nu,m}(t))
[X_1(t),\cdots,X_h(t)]
\big|_E
\le
L_h\prod_{i=1}^h|X_i(t)|_{\cU}.
\)
We estimate these products separately according to the number
of blocks.

\medskip
\noindent\textbf{Case (a): Partitions with two blocks.}
If \(h=2\), then \(j_i\le k-1\), and \(s_{j_i}\ge s_{k-1}\).
The induction hypothesis and the zero extensions give
\[
\|X_i\|_{L^{s_{k-1}}(\Omega;L^2(0,T;\cU))}
\le
(\sqrt T+1)a_{j_i}.
\]
Then, the Cauchy--Schwarz inequality in time and H\"older's inequality in probability imply
\bel{eq:two}
\Big\|
\int_0^T|X_1(t)|_{\cU}|X_2(t)|_{\cU}\rd t
\Big\|_{L^{s_{k-1}/2}(\Omega)}
\le
(\sqrt T+1)^2a_{j_1}a_{j_2}.
\ee
Since \(s_k=s_{k-1}/k\le s_{k-1}/2\), the same upper bound
holds for the \(L^{s_k}(\Omega)\)-norm.

\medskip
\noindent\textbf{Case (b): Partitions with at least three blocks.}
If \(h\ge3\), then \(j_i\le k-2\). The component $D^{j_i}_{\mathbf a_{A_i}}y^{\nu,m}(t)$ of
\(X_i(t)\) is bounded in \(L^{s_{k-1}}(\Omega;E)\) by
\(a_{j_i}\). 
Since \(j_i\le k-2\), we have
\(
s_{j_i}\ge s_{k-1},
\) and
\(s_{j_i+1}\ge s_{k-1}.
\)
For \(m\ge1\), applying \eqref{eq:point-Y} with \(k=j_i+1\)
therefore gives
\[
\begin{aligned}
\|D^{j_i}_{\mathbf a_{A_i}}Y^{\nu,m}(t)\|_
 {L^{s_{k-1}}(\Omega;E_d)}
\le
\|D^{j_i}_{\mathbf a_{A_i}}Y^{\nu,m}(t)\|_
 {L^{s_{j_i+1}}(\Omega;E_d)}
\le
\sqrt d\,C^\nu_{j_i+1,m-1}
\le
\sqrt d\,c_{j_i+1}
\end{aligned}
\]
for almost every \(t\in(0,T)\) and \(\mathbf a\in J^k\).
For \(m=0\), all \(X_i\) vanish, and the same bound holds.
Minkowski's integral inequality and H\"older's inequality give
\begin{align}
\Big\|
\int_0^T\prod_{i=1}^h|X_i(t)|_{\cU}\rd t
\Big\|_{L^{s_{k-1}/h}(\Omega)}
\le
\int_0^T
\prod_{i=1}^h
\|X_i(t)\|_{L^{s_{k-1}}(\Omega;\cU)}
\rd t
\le
T\prod_{i=1}^h
\bigl(a_{j_i}+\sqrt d\,c_{j_i+1}\bigr).
\label{eq:many}
\end{align}
Here \(s_{k-1}/h\ge s_k>1\), because \(h\le k\).
Hence the same estimate controls the
\(L^{s_k}(\Omega)\)-norm.

\medskip
By the triangle inequality, \eqref{eq:two}, and
\eqref{eq:many},
\[
\begin{aligned}
\mathcal R^\nu_{k,m}
\le
L_2(\sqrt T+1)^2
\sum_{\substack{\pi\in\cP_k\\|\pi|=2}}
\prod_{A\in\pi}a_{|A|}
+
T\sum_{h=3}^k L_h
\sum_{\substack{\pi\in\cP_k\\|\pi|=h}}
\prod_{A\in\pi}
\bigl(a_{|A|}+\sqrt d\,c_{|A|+1}\bigr).
\end{aligned}
\]
All constants on the right-hand side involve derivative orders
strictly below \(k\), and hence are finite by the induction
hypothesis. Since the sums are finite and independent of
\(\nu,m\), we obtain
\(
\sup_{\nu\ge1,\,m\ge0}\mathcal R^\nu_{k,m}<\infty.
\)
Since \(A^\nu_{k,0}=0\), the recursion \eqref{eq:rec} yields
\(a_k<\infty\). Equation \eqref{eq:C-rec} then gives
\(c_k<\infty\). This closes the induction.
\end{proof}

The following proposition converts the preceding uniform bounds
into estimates for \(D^jU^{\nu,m}\) in
\(L^{2r/j}(\Omega\times(0,T);\fH^{\otimes j}\otimes\cU)\),
for \(1\le j\le r\).

\begin{proposition}
\label{prop:mixed}
Assume \(\Fr\), \(\Xrq\), and $q>2r\,r!$.
For \(1\le j\le r\), set \(p_j=2r/j\). Then
\bel{eq:Hj}
\sup_{\nu\ge1,\,m\ge0}
\|D^jU^{\nu,m}\|_
 {L^{p_j}(\Omega\times(0,T);
 \fH^{\otimes j}\otimes\cU)}
\le H_j,
\qquad 1\le j\le r,
\ee
where
\bel{w1123e0}
H_j=
\left\{
\begin{aligned}
&
T^{1/p_j}(dT)^{j/2}
\bigl(a_j+\sqrt d\,c_{j+1}\bigr),
&&1\le j<r,\\
&
(dT)^{r/2}\sqrt{T+1}\,a_r, &&j=r,\\
\end{aligned}
\right.
\ee
and \(a_j,c_j\) are the constants in \eqref{eq:uniform}.
\end{proposition}

\begin{proof}
For \(m=0\), all derivatives vanish. Suppose \(m\ge1\).
First let \(1\le j<r\). By \eqref{eq:qchoice}, it follows that
\(
p_j\le2r<s_r\le\min\{s_j,s_{j+1}\}.
\)
The bounds \eqref{eq:uniform} and \eqref{eq:point-Y},
together with the zero extensions before the active intervals,
therefore imply
\[
\esssup_{(t,\mathbf a)\in(0,T)\times J^j}
\|D^j_{\mathbf a}U^{\nu,m}(t)\|_{L^{p_j}(\Omega;\cU)}
\le a_j+\sqrt d\,c_{j+1}.
\]
Since \(p_j/2\ge1\), Minkowski's integral inequality and
\eqref{eq:kernelnorm} give, for almost every \(t\),
\begin{align}
\|D^jU^{\nu,m}(t)\|_
 {L^{p_j}(\Omega;\fH^{\otimes j}\otimes\cU)}^2
\le
\int_{J^j}
\|D^j_{\mathbf a}U^{\nu,m}(t)\|_
 {L^{p_j}(\Omega;\cU)}^2
\rd\lambda^j(\mathbf a)
\le
(dT)^j\bigl(a_j+\sqrt d\,c_{j+1}\bigr)^2.
\label{eq:minkowski-mixed}
\end{align}
Taking the \(p_j/2\)-th power and integrating over \((0,T)\)
proves \eqref{eq:Hj} for \(j<r\).

For \(j=r\), we have \(p_r=2\).
By Tonelli's theorem, the vanishing property in
Lemma~\ref{lem:picard-derivative}, and \eqref{eq:uniform}, it follows that
\[
\begin{aligned}
\dbE\int_0^T
\|D^rY^{\nu,m}(t)\|_
 {\fH^{\otimes r}\otimes E_d}^2\rd t
=
\int_{J^r}
\dbE\int_{\theta_*(\mathbf a)}^T
|D^r_{\mathbf a}Y^{\nu,m}(t)|_F^2\rd t
\rd\lambda^r(\mathbf a)
\le
(dT)^r a_r^2.
\end{aligned}
\]
Indeed, for almost every \(\mathbf a\in J^r\),
\(s_r>2\) and \(e^{\beta t}\ge1\) imply
\[
\begin{aligned}
\dbE\int_{\theta_*(\mathbf a)}^T
|D^r_{\mathbf a}Y^{\nu,m}(t)|_F^2\rd t
\le
\|D^r_{\mathbf a}Y^{\nu,m}\|_
{L^{\beta,s_r}_\dbF
(\Omega;L^2(\theta_*(\mathbf a),T;E_d))}^2
\le (A^\nu_{r,m})^2
\le a_r^2,
\end{aligned}
\]
where the last two inequalities follow from
\eqref{eq:A} and \eqref{eq:uniform}.
Similarly,
\[
\begin{aligned}
\dbE\int_0^T
\|D^ry^{\nu,m}(t)\|_
 {\fH^{\otimes r}\otimes E}^2\rd t
\le
T\int_{J^r}
\dbE\Big[\sup_{\theta_*(\mathbf a)\le t\le T}
|D^r_{\mathbf a}y^{\nu,m}(t)|_E^2\Big]
\rd\lambda^r(\mathbf a)
\le
T(dT)^r a_r^2.
\end{aligned}
\]
Since \(\cU=E\times E_d\) carries the Hilbert product norm,
adding these estimates and taking square roots gives
\[
\|D^rU^{\nu,m}\|_
 {L^2(\Omega\times(0,T);
 \fH^{\otimes r}\otimes\cU)}
\le
(dT)^{r/2}\sqrt{T+1}\,a_r.
\]
This completes the proof.
\end{proof}

\subsection{Malliavin regularity of the exact solution}\label{sec:limit}

The following result passes the uniform derivative bounds
to the BSDE solution and establishes the Malliavin regularity
of its generator required for the chaos truncation estimate.

\begin{proposition}\label{prop:limit}
Assume \(\Fr\), \(\Xrq\), and \eqref{eq:qchoice}.
Then BSDE \eqref{bsde0} has a unique solution
\(
U=(y,Y)\in L^{q}_\dbF(\Omega;C([0,T];E))\times L^{q}_\dbF(\Omega;L^2(0,T;E_d)).
\)
For \(p_j=2r/j\), its Malliavin derivatives satisfy
\bel{w1123e1}
\|D^jU\|_
 {L^{p_j}(\Omega\times(0,T);
 \fH^{\otimes j}\otimes\cU)}
\le H_j,
\qquad 1\le j\le r,
\ee
where \(H_j\) are the constants in \rf{w1123e0}.
Moreover, \(F(t)=f(t,U(t))\) belongs to
\(L^2(0,T;\dbD^{r,2}(E))\), and
\bel{eq:Br-explicit}
\begin{aligned}
\dbE\big[\|D^r\xi\|_{\fH^{\otimes r}\otimes E}^2\big]
+
\dbE\int_0^T
\|D^rF(t)\|_{\fH^{\otimes r}\otimes E}^2\rd t
\le
(dT)^rK^2
+
\Big(
\sum_{\pi\in\cP_r}
L_{|\pi|}\prod_{A\in\pi}H_{|A|}
\Big)^2.
\end{aligned}
\ee
\end{proposition}

\begin{proof}
\noindent\textbf{Step 1. Convergence of the smoothed solutions.}
Use the same weight \(\beta\) as in
Proposition~\ref{prop:uniform}. By Corollary~\ref{cor:Picard},
the original data \((f,\xi)\) and the smoothed data
\((f_\nu,\xi_\nu)\) define unique fixed points \(U\) and
\(U^\nu\) in \(L^{\b,q}_\dbF(\Omega;C([0,T];E))\times L^{\beta,q}_\dbF(\Omega;L^2(0,T;E_d))\).
Set
\beq
\|\cd\|_{\dbS_\beta^q\times \dbH_\beta^q}\deq\|\cd\|_{L^{\b,q}_\dbF(\Omega;C([0,T];E))\times L^{\beta,q}_\dbF(\Omega;L^2(0,T;E_d))}.
\eeq
Since all generators have Lipschitz constant at most \(L_1\),
the data stability estimate \eqref{eq:datastability} gives
\[
\|U^\nu-U\|_{\dbS_\beta^q\times \dbH_\beta^q}
\le
2C_qe^{\beta T}
\big(
\|\xi_\nu-\xi\|_{L^q(\Omega;E)}
+T\varepsilon_\nu
\big)
\longrightarrow0.
\]
Equivalence of the weighted and unweighted norms gives existence
and uniqueness in the space \(L^{q}_\dbF(\Omega;C([0,T];E))\times L^{q}_\dbF(\Omega;L^2(0,T;E_d))\).

\medskip
\noindent\textbf{Step 2. Verification of \rf{w1123e1}.}
For each \(\nu\), let \(\mathcal T_\nu\) be the Picard map
associated with the smoothed data \((f_\nu,\xi_\nu)\).
Its unique fixed point \(U^\nu\) was obtained in Step~1, whereas
the iterates defined in \eqref{eq:picard} satisfy
\(
U^{\nu,0}=0,\,
U^{\nu,m+1}=\mathcal T_\nu U^{\nu,m}.
\)

The first iterate \(\mathcal T_\nu(0)\) solves the linear equation
with terminal value \(\xi_\nu\) and driver \(f_\nu(t,0)\).
By \eqref{eq:lin1}, \eqref{eq:smooth-xi}, and the uniform bound
on \(f_\nu(t,0)\), it follows that
\(
\sup_{\nu\ge1}\|\mathcal T_\nu(0)\|_{\dbS_\beta^q\times \dbH_\beta^q}<\infty.
\)
Since \(\mathcal T_\nu\) has contraction constant at most \(1/2\),
\beq
\|U^\nu\|_{\dbS_\beta^q\times \dbH_\beta^q}
=
\|\mathcal T_\nu U^\nu\|_{\dbS_\beta^q\times \dbH_\beta^q}
\le
\frac12\|U^\nu\|_{\dbS_\beta^q\times \dbH_\beta^q}+\|\mathcal T_\nu(0)\|_{\dbS_\beta^q\times \dbH_\beta^q}.
\eeq
Thus
\(
\sup_{\nu\ge1}\|U^\nu\|_{\dbS_\beta^q\times \dbH_\beta^q}<\infty.
\)
Repeated application of the contraction estimate gives
\beq
\|U^{\nu,m}-U^\nu\|_{\dbS_\beta^q\times \dbH_\beta^q}
\le
2^{-m}\|U^{\nu,0}-U^\nu\|_{\dbS_\beta^q\times \dbH_\beta^q}
=
2^{-m}\|U^\nu\|_{\dbS_\beta^q\times \dbH_\beta^q}
\le C2^{-m},
\eeq
where \(C\) is independent of \(\nu,m\).

Set \(V_\nu=U^{\nu,\nu}\). Combining this estimate with Step~1,
we obtain
\[
\|V_\nu-U\|_{\dbS_\beta^q\times \dbH_\beta^q}
\le
C2^{-\nu}+\|U^\nu-U\|_{\dbS_\beta^q\times \dbH_\beta^q}
\longrightarrow0.
\]
Since \(\beta\ge0\) and \(q\ge2\), this implies
\(
V_\nu\longrightarrow U\)
in \(L^2(\Omega\times(0,T);\cU).
\)
Moreover, Proposition~\ref{prop:mixed} gives
\[
\|D^jV_\nu\|_
 {L^{p_j}(\Omega\times(0,T);
 \fH^{\otimes j}\otimes\cU)}
\le H_j,
\qquad
p_j=\frac{2r}{j},
\quad 1\le j\le r.
\]
Applying Lemma~\ref{lem:weakclose}, we conclude that
\beq
&U\in L^2(0,T;\dbD^{r,2}(\cU)),\\
\mbox{and}\q&
\|D^jU\|_
 {L^{p_j}(\Omega\times(0,T);
 \fH^{\otimes j}\otimes\cU)}
\le H_j,
\qquad 1\le j\le r.
\eeq
That settles the assertion \rf{w1123e1}.

\medskip
\noindent\textbf{Step 3. Verification of \rf{eq:Br-explicit}.}
Set
\(
G_\nu(t)=f_\nu(t,V_\nu(t))=F^{\nu,\nu}(t).
\)
Uniform approximation of \(f\) and its Lipschitz property in Lemma \ref{prop:generatorapprox} give
\[
\begin{aligned}
\|G_\nu-F\|_{L^2(\Omega\times(0,T);E)}
&\le
\sqrt T\,\varepsilon_\nu
+
L_1\|V_\nu-U\|_{L^2(\Omega\times(0,T);\cU)}
\longrightarrow0.
\end{aligned}
\]

For every \(\pi\in\cP_k\) with $1\leq k\leq r$,
\(
\sum_{A\in\pi}\frac1{p_{|A|}}
=
\sum_{A\in\pi}\frac{|A|}{2r}
=
\frac{k}{2r}.
\)
\eqref{eq:FDB-norm},
H\"older's inequality on \(\Omega\times(0,T)\), and
\eqref{eq:Hj} yield
\bel{eq:composite}
\|D^kG_\nu\|_
 {L^{2r/k}(\Omega\times(0,T);
 \fH^{\otimes k}\otimes E)}
\le
\sum_{\pi\in\cP_k}
L_{|\pi|}\prod_{A\in\pi}H_{|A|}.
\ee
Since \(2r/k\ge2\), Lemma~\ref{lem:weakclose} implies
\(
F\in L^2(0,T;\dbD^{r,2}(E)),
\)
and the bounds in \eqref{eq:composite} pass to \(D^kF\).
In particular,
\[
\dbE\int_0^T
\|D^rF(t)\|_{\fH^{\otimes r}\otimes E}^2\rd t
\le
\Big(
\sum_{\pi\in\cP_r}
L_{|\pi|}\prod_{A\in\pi}H_{|A|}
\Big)^2.
\]
Finally, \eqref{eq:kernelnorm}, \eqref{eq:xidata}, and \(q\ge2\)
give
\[
\begin{aligned}
\dbE\big[\|D^r\xi\|_{\fH^{\otimes r}\otimes E}^2\big]
=
\int_{J^r}
\|D^r_{\mathbf a}\xi\|_{L^2(\Omega;E)}^2
\rd\lambda^r(\mathbf a)
\le(dT)^rK^2.
\end{aligned}
\]
Adding these two estimates proves \eqref{eq:Br-explicit}.
\end{proof}

For \(G\in L^2(\Omega;V)\), its Wiener chaos expansion is
\bel{eq:chaos}
G=\sum_{m=0}^{\infty}I_m(g_m),
\qquad
g_m\in\fH^{\odot m}\otimes V,
\ee
with convergence in \(L^2(\Omega;V)\).
For \(m\ge1\), \(I_m(g_m)\) denotes the \(V\)-valued multiple
Wiener--It\^o integral of order \(m\) with kernel \(g_m\) with respect to the isonormal Gaussian process \(\dbW\).
We use the convention \(I_0(g_0)=g_0=\dbE [G]\) and the normalization
\[
\dbE\bigl[|I_m(g_m)|_V^2\bigr]
=
m!\,\|g_m\|_{\fH^{\otimes m}\otimes V}^2.
\]
Here \(\fH^{\odot m}\) denotes the symmetric tensor power
of \(\fH\). Thus, \(g_m\) is invariant under permutations
of the arguments \(a_i=(\theta_i,\ell_i)\), with each time
parameter and its Brownian component index permuted together.
Wiener chaoses of different orders are mutually orthogonal.

The following lemma bounds the chaos truncation error in terms
of the \(r\)-th Malliavin derivative, with explicit dependence
on the truncation order \(M\).

\begin{lemma}\label{lem:tail}
Let \(G\in\dbD^{r,2}(V)\), where \(r\ge1\).
Then
\bel{eq:chaosD}
\dbE\big[\|D^rG\|_{\fH^{\otimes r}\otimes V}^2\big]
=
\sum_{m=r}^{\infty}
\frac{(m!)^2}{(m-r)!}
\|g_m\|_{\fH^{\otimes m}\otimes V}^2.
\ee
Moreover, for every \(M\ge r-1\),
\bel{eq:tail}
\dbE\big[|G-\Gamma_MG|_V^2\big]
\le
Q_{M,r}^{-1}
\dbE\big[\|D^rG\|_{\fH^{\otimes r}\otimes V}^2\big],
\ee
where
\bel{eq:QMr}
Q_{M,r}
=
(M+1)M\cdots(M+2-r)
=
\frac{(M+1)!}{(M+1-r)!}.
\ee
\end{lemma}

\begin{proof}
By \cite[Proposition~1.2.2 and the subsequent higher-order
identity]{Nualart06}, applied componentwise, and the
multiple-integral isometry,
\[
\begin{aligned}
\dbE\big[\|D^rG\|_{\fH^{\otimes r}\otimes V}^2\big]
=
\sum_{m=r}^{\infty}
\frac{m!}{(m-r)!}
\dbE\big[|I_m(g_m)|_V^2\big]
=
\sum_{m=r}^{\infty}
\frac{(m!)^2}{(m-r)!}
\|g_m\|_{\fH^{\otimes m}\otimes V}^2.
\end{aligned}
\]
This proves \eqref{eq:chaosD}.
For \(m\ge M+1\ge r\),
\(
\frac{m!}{(m-r)!}
=
m(m-1)\cdots(m-r+1)
\ge Q_{M,r}.
\)
Orthogonality of the Wiener chaoses therefore gives
\[
\begin{aligned}
\dbE\big[|G-\Gamma_MG|_V^2\big]
&=
\sum_{m=M+1}^{\infty}
m!\,\|g_m\|_{\fH^{\otimes m}\otimes V}^2
\le
Q_{M,r}^{-1}
\dbE\big[\|D^rG\|_{\fH^{\otimes r}\otimes V}^2\big].
\end{aligned}
\]
This proves \eqref{eq:tail}.
\end{proof}

Combining Proposition~\ref{prop:limit} with Lemma~\ref{lem:tail}, we obtain the following result on the Malliavin regularity of the BSDE solution and its generator, together with high-order chaos truncation estimates for \(\xi\) and \(F(t)=f(t,U(t))\).

\begin{theorem}\label{thm:regularity}
Assume \(\Fr\), \(\Xrq\), and \eqref{eq:qchoice}. Equation \eqref{bsde0}
has a unique solution \(U\deq (y,Y)\in L^{q}_\dbF(\Omega;C([0,T];E))\times L^{q}_\dbF(\Omega;L^2(0,T;E_d))\). For \(1\le j\le r\),
\bel{eq:regU}
D^jU\in
 L^{2r/j}\bigl(\Omega\times(0,T);\fH^{\otimes j}\otimes\cU\bigr).
\ee
Moreover, \(F\in L^2(0,T;\dbD^{r,2}(E))\), and
\bel{eq:Br}
B_r=\dbE\|D^r\xi\|_{\fH^{\otimes r}\otimes E}^{2}
 +\dbE\int_0^T\|D^rF(t)\|_{\fH^{\otimes r}\otimes E}^{2}\rd t
 \le C(d,n,r,q,T,K,L_0,\cdots,L_r).
\ee
For every \(M\ge r-1\),
\bel{eq:tailboth}
\dbE\big[|\xi-\Gamma_M\xi|^2\big]
+\dbE\int_0^T|F(t)-\Gamma_M F(t)|^2\rd t
\le\frac{B_r}{Q_{M,r}}.
\ee
\end{theorem}

\begin{proof}
Proposition~\ref{prop:limit} gives existence, uniqueness,
the asserted Malliavin regularity, and
\eqref{eq:regU}--\eqref{eq:Br}.

For every \(M\ge r-1\), applying Lemma~\ref{lem:tail}
to \(\xi\in\dbD^{r,2}(E)\) yields
\[
\dbE\big[|\xi-\Gamma_M\xi|^2\big]
\le
Q_{M,r}^{-1}
\dbE\|D^r\xi\|_{\fH^{\otimes r}\otimes E}^2.
\]
Since \(F\in L^2(0,T;\dbD^{r,2}(E))\), the same lemma
applies to \(F(t)\) for almost every \(t\in(0,T)\).
Integrating the resulting estimate gives
\[
\dbE\int_0^T|F(t)-\Gamma_MF(t)|_E^2\rd t
\le
Q_{M,r}^{-1}
\dbE\int_0^T
\|D^rF(t)\|_{\fH^{\otimes r}\otimes E}^2\rd t.
\]
Adding these two inequalities and using the definition
of \(B_r\) proves \eqref{eq:tailboth}.
\end{proof}

\subsection{Finite-dimensional projections and convergence}
\label{sec:finite-error}

In this subsection, we analyze the projections onto finitely many Gaussian coordinates and establish the final convergence estimate for the finite transposition method.
We describe these projections on each Wiener chaos, establish their commutation with conditional expectation at the partition points, and estimate the terminal projection error.
Combining these estimates with the preceding Malliavin regularity and chaos truncation bounds yields an error bound with explicit dependence on the time step \(\tau\) and the truncation order \(M\).

The following proposition shows that conditioning on \(\cF_t\)
commutes with chaos truncation.

\begin{proposition}
\label{prop:adapted}
For \(g_m\in\fH^{\odot m}\otimes V\) and \(t\in[0,T]\),
\bel{eq:conditional-chaos}
\dbE[I_m(g_m)\,|\,\cF_t]
=
I_m\bigl((P_t^{\otimes m}\otimes I_V)g_m\bigr).
\ee
Consequently, for every \(G\in L^2(\Omega;V)\),
\bel{eq:commute}
\Gamma_M\dbE[G\,|\,\cF_t]
=
\dbE[\Gamma_MG\,|\,\cF_t].
\ee
\end{proposition}

\begin{proof}
Let
\(
A_t=\{(\theta,\ell)\in J:\theta\le t\}.
\)
Under the identification \(\fH=L^2(J,\lambda)\),
\(P_t\) is multiplication by \(\ind_{A_t}\).
Since \(\cG_{P_t}=\cF_t\),
\cite[Lemma~1.2.5]{Nualart06}, applied componentwise, gives
\[
\dbE[G\,|\,\cF_t]
=
\sum_{m=0}^{\infty}
I_m\bigl((P_t^{\otimes m}\otimes I_V)g_m\bigr),
\]
with convergence in \(L^2(\Omega;V)\).
Taking \(G=I_m(g_m)\) proves \eqref{eq:conditional-chaos}.
Projecting the series onto chaos orders \(0,\cdots,M\)
gives \eqref{eq:commute}.
%
\end{proof}

The finite-dimensional approximation restricts both the total Hermite
degree and the number of Gaussian coordinates. The following lemma
identifies the associated projection on each Wiener chaos.

\begin{lemma}
\label{lem:projection}
Let \(G\in L^2(\Omega;V)\) have the Wiener chaos expansion
\(G=\sum_{m=0}^{\infty}I_m(g_m)\), where
\(g_m\in\fH^{\odot m}\otimes V\).
For the orthogonal projections \(P_N\) and $\Gamma_M^N$, onto $\Span\{h_{i,\ell}\,:\,1\leq i\leq N,\, 1\leq \ell\leq d\}$ with $h_{i,\ell}$ defined in \rf{eq:coordinates} and \(\cH^M(N)\otimes V\) respectively, it holds
\bel{eq:finite-proj}
\Gamma_M^N G
=
\sum_{m=0}^M
I_m\bigl((P_N^{\otimes m}\otimes I_V)g_m\bigr),
\ee
where \(P_N^{\otimes0}\otimes I_V\) is understood as \(I_V\).
Moreover, for every grid node \(t_k\),
\bel{eq:grid-commute}
\Gamma_M^N\dbE[G\,|\,\cF_{t_k}]
=
\dbE[\Gamma_M^N G\,|\,\cF_{t_k}]
\in\cH^M(k)\otimes V.
\ee
\end{lemma}

\begin{proof}
Set \(K=dN\), and enumerate the orthonormal grid basis as
\(e_1,\cdots,e_K\). Extend it to an orthonormal basis
\(\{e_j\}_{j\ge1}\) of \(\fH\), and write
\(Z_j=\dbW(e_j)\). Thus, \(Z_1,\cdots,Z_K\) are the grid
coordinates, and
\[
P_Ne_j=
\begin{cases}
e_j,&1\le j\le K,\\
0,&j>K.
\end{cases}
\]

For \(m\ge1\), let \(\mathcal A_m\) denote the set of
finitely supported multi-indices
\(\alpha=(\alpha_j)_{j\ge1}\) with
\(\alpha_j\in\mathbb N_0\) and \(|\alpha|=m\). Put
\[
\alpha!=\prod_{j\ge1}\alpha_j!,
\qquad
e_\alpha
=
\operatorname{Sym}
\bigl(
e_1^{\otimes\alpha_1}\otimes
e_2^{\otimes\alpha_2}\otimes\cdots
\bigr),
\]
where \(\operatorname{Sym}\) denotes the average over all
permutations of the \(m\) tensor factors.
Since the ordered tensor products of the \(e_j\)'s form an
orthonormal basis of \(\fH^{\otimes m}\), the tensors
\(\{e_\alpha:\alpha\in\mathcal A_m\}\) form an orthogonal
basis of \(\fH^{\odot m}\), with
\(
\|e_\alpha\|_{\fH^{\otimes m}}^2=\frac{\alpha!}{m!}.
\)
Indeed, the symmetrization defining \(e_\alpha\) contains
\(m!/\alpha!\) distinct mutually orthogonal ordered tensors,
each with coefficient \(\alpha!/m!\).

With the Hermite polynomials given in \rf{w1208e2}, define
\(
H_\alpha(Z)
=
\prod_{j\ge1}H_{\alpha_j}(Z_j).
\)
The Wiener--Itô correspondence gives
\(
I_m(e_\alpha)=\a!\,H_\alpha(Z).
\)
In particular,
\[
\dbE[H_\alpha(Z)H_\beta(Z)]
=
\begin{cases}
1/\alpha!,&\alpha=\beta,\\
0,&\alpha\ne\beta.
\end{cases}
\]
Thus, Hermite products of distinct multi-indices are
orthogonal, and those with \(|\alpha|=m\) form an orthogonal
basis of the \(m\)-th Wiener chaos.

For each \(m\ge1\), write
\(
g_m=\sum_{\alpha\in\mathcal A_m}e_\alpha\otimes v_\alpha
\in \fH^{\odot m}\otimes V,
\)
where \(v_\alpha\in V\) are the expansion coefficients. 
The Wiener--Itô isometry then yields
\[
I_m(g_m)
=
\sum_{\alpha\in\mathcal A_m}\alpha!\,H_\alpha(Z)v_\alpha
\quad\text{in }L^2(\Omega;V).
\]

Define
\(
\mathcal A_m^K
=
\{\alpha\in\mathcal A_m:\alpha_j=0
  \text{ for every }j>K\}.
\)
By the action of \(P_N\) on the basis vectors,
\[
P_N^{\otimes m}e_\alpha
=
\begin{cases}
e_\alpha,&\alpha\in\mathcal A_m^K,\\
0,&\alpha\notin\mathcal A_m^K.
\end{cases}
\]
Consequently,
\[
I_m\bigl((P_N^{\otimes m}\otimes I_V)g_m\bigr)
=
\sum_{\alpha\in\mathcal A_m^K}
\alpha!\,H_\alpha(Z)v_\alpha.
\]
The right-hand side is precisely the orthogonal projection
of \(I_m(g_m)\) onto the \(V\)-valued Hermite products of
total degree \(m\) involving only the grid coordinates.

By definition, \(\cH^M(N)\) is spanned by the Hermite
products \(H_\alpha(Z)\) with
\(\alpha_j=0\) for \(j>K\) and \(|\alpha|\le M\).
Orthogonality of the Wiener chaoses therefore gives
\[
\Gamma_M^N G
=
g_0+
\sum_{m=1}^M
I_m\bigl((P_N^{\otimes m}\otimes I_V)g_m\bigr),
\]
which is \eqref{eq:finite-proj}.

It remains to prove \eqref{eq:grid-commute}.
By Proposition~\ref{prop:adapted} and the \(L^2\)-continuity
of conditional expectation, we have
\(
\dbE[G\,|\,\cF_{t_k}]
=
\sum_{m=0}^{\infty}
I_m\bigl((P_{t_k}^{\otimes m}\otimes I_V)g_m\bigr).
\)
Applying \eqref{eq:finite-proj}, we obtain
\[
\Gamma_M^N\dbE[G\,|\,\cF_{t_k}]
=
\sum_{m=0}^M
I_m\bigl(((P_NP_{t_k})^{\otimes m}\otimes I_V)g_m\bigr).
\]
Similarly,
\[
\dbE[\Gamma_M^N G\,|\,\cF_{t_k}]
=
\sum_{m=0}^M
I_m\bigl(((P_{t_k}P_N)^{\otimes m}\otimes I_V)g_m\bigr).
\]
Corollary~\ref{cor:cutoff}\textup{(2)} gives
\(
P_NP_{t_k}=P_{t_k}P_N=P_{N,k}.
\)
Hence the preceding two expressions coincide. Moreover,
\(\operatorname{Ran}(P_{N,k})\) is spanned by the grid basis
functions associated with the first \(k\) time intervals.
Their common value therefore involves only the corresponding
Gaussian coordinates and has total Hermite degree at most
\(M\). It belongs to \(\cH^M(k)\otimes V\), which completes
the proof.
\end{proof}

The following lemma bounds the error caused by restricting
the Gaussian coordinates in terms of the first Malliavin derivative,
uniformly in the chaos truncation order \(M\).

\begin{lemma}\label{lem:direction}
For every \(G\in\dbD^{1,2}(V)\), it holds
\bel{eq:direction}
\dbE\big[|\Gamma_M G-\Gamma_M^N G|_V^2\big]
\le
\dbE\big[\|((I-P_N)\otimes I_V)DG\|_{\fH\otimes V}^2\big].
\ee
\end{lemma}

\begin{proof}
Write \(P=P_N\), \(Q=I-P\), and let
\(G=\sum_{m=0}^{\infty}I_m(g_m)\) be the Wiener chaos
expansion of \(G\).
All tensor operators below are understood to act as the
identity on \(V\).

For \(m\ge1\), we have
\bel{eq:telescoping}
I^{\otimes m}-P^{\otimes m}
=
\sum_{i=1}^m
P^{\otimes(i-1)}\otimes Q\otimes I^{\otimes(m-i)}.
\ee
The summands on the right-hand side have pairwise orthogonal ranges.
Let
\[
Q_i=I^{\otimes(i-1)}\otimes Q\otimes I^{\otimes(m-i)}.
\]
By orthogonality and the contractivity of \(P\),
\[
\begin{aligned}
&\bigl\|
\bigl((I^{\otimes m}-P^{\otimes m})\otimes I_V\bigr)g_m
\bigr\|_{\fH^{\otimes m}\otimes V}^2
=
\sum_{i=1}^m
\bigl\|
\bigl((
P^{\otimes(i-1)}\otimes Q
\otimes I^{\otimes(m-i)})\otimes I_V
\bigr)g_m
\bigr\|_{\fH^{\otimes m}\otimes V}^2\\
&\qq\quad\le
\sum_{i=1}^m
\|(Q_i\otimes I_V)g_m\|_{\fH^{\otimes m}\otimes V}^2
=
m\|(Q_1\otimes I_V)g_m\|_{\fH^{\otimes m}\otimes V}^2.
\end{aligned}
\]
where the last equality follows from the symmetry of \(g_m\).

Using \eqref{eq:finite-proj}, chaos orthogonality, and
the Wiener--It\^o isometry, we obtain
\[
\begin{aligned}
\dbE\big[|\Gamma_MG-\Gamma_M^NG|_V^2\big]
&=
\sum_{m=1}^M
m!\,
\bigl\|
\bigl((I^{\otimes m}-P^{\otimes m})\otimes I_V\bigr)g_m
\bigr\|_{\fH^{\otimes m}\otimes V}^2\\
&\le
\sum_{m=1}^M
m\,m!\,
\|(Q_1\otimes I_V)g_m\|_{\fH^{\otimes m}\otimes V}^2\\
&\le
\sum_{m=1}^{\infty}
m^2(m-1)!\,
\|(Q_1\otimes I_V)g_m\|_{\fH^{\otimes m}\otimes V}^2\\
&=
\dbE\big[\|(Q\otimes I_V)DG\|_{\fH\otimes V}^2\big].
\end{aligned}
\]
The final equality follows from the chaos expansion of
the first Malliavin derivative. This proves
\eqref{eq:direction}.
\end{proof}

As an application of this result, combined with
Lemma~\ref{lem:tail}, we obtain the following estimate
for the terminal projection error.

\begin{corollary}\label{cor:terminal-error}
If \(\xi\in\dbD^{r,2}(E)\) and \eqref{eq:xiHolder} holds,
then, for every \(M\ge r-1\),
\bel{eq:terminal-error}
\dbE\big[|\xi-\Gamma_M^N\xi|_E^2\big]
\le
Q_{M,r}^{-1}
\dbE\big[\|D^r\xi\|_{\fH^{\otimes r}\otimes E}^2\big]
+\frac{TL_\xi}{6}\tau.
\ee
\end{corollary}

\begin{proof}
The difference \(\xi-\Gamma_M\xi\) is orthogonal to all
Wiener chaoses of orders \(0,\cdots,M\), whereas
\(\Gamma_M\xi-\Gamma_M^N\xi\) belongs to their direct sum.
Consequently,
\[
\dbE\big[|\xi-\Gamma_M^N\xi|_E^2\big]
=
\dbE\big[|\xi-\Gamma_M\xi|_E^2\big]
+
\dbE\big[|\Gamma_M\xi-\Gamma_M^N\xi|_E^2\big].
\]
Applying Lemmas~\ref{lem:tail} and~\ref{lem:direction}
to the two terms, respectively, gives
\[
\dbE\big[|\xi-\Gamma_M^N\xi|_E^2\big]
\le
Q_{M,r}^{-1}
\dbE\big[\|D^r\xi\|_{\fH^{\otimes r}\otimes E}^2\big]
+
\dbE\big[\|((I-P_N)\otimes I_E)D\xi\|_{\fH\otimes E}^2\big].
\]

It remains to estimate the second term.
On each grid interval \(I_i\), the projection \(P_N\)
replaces each Brownian component of \(D\xi\) by its
time average. For any \(v\in L^2(I_i;E)\), we have
\[
\int_{I_i}\Big|v(\theta)-\tau^{-1}\int_{I_i}v(s)\rd s\Big|_E^2\rd\theta
=
\frac{1}{2\tau}
\int_{I_i}\int_{I_i}
|v(\theta)-v(\theta')|_E^2
\rd\theta\rd\theta'.
\]
Applying this identity to each component of \(D\xi\),
taking expectations, and using \eqref{eq:xiHolder},
we obtain
\begin{align}
&\dbE\big[\|((I-P_N)\otimes I_E)D\xi\|_{\fH\otimes E}^2\big]
=
\frac{1}{2\tau}
\sum_{i=1}^N
\int_{I_i}\int_{I_i}
\sum_{\ell=1}^d
\dbE\big[|D_\theta^\ell\xi-D_{\theta'}^\ell\xi|_E^2\big]
\rd\theta\rd\theta'
\notag\\
&\qquad\le
\frac{L_\xi}{2\tau}
\sum_{i=1}^N
\int_{I_i}\int_{I_i}
|\theta-\theta'|\rd\theta\rd\theta'
=
\frac{TL_\xi}{6}\tau.
\label{eq:time-proj}
\end{align}
Combining the preceding estimates proves
\eqref{eq:terminal-error}.
\end{proof}

We now derive an error estimate for the finite transposition
solution with explicit dependence on the time step \(\tau\)
and the chaos truncation order \(M\).
Theorem~\ref{thm:regularity} controls the chaos truncation errors
for the terminal value and the generator, while
Corollary~\ref{cor:terminal-error} also accounts for the restriction
of the terminal approximation to finitely many Gaussian coordinates.
Substituting these bounds into Theorem~\ref{thm-error} yields
the following convergence estimate.

\begin{theorem}[High-order error of the finite transposition solution]
\label{thm:FTM}
In addition to the assumptions of
Theorem~\ref{thm:regularity}, suppose that
\(\mathrm{(P)}\) and \(\mathrm{(T)}\) hold.
Choose the terminal approximation
\(
\xi^\pi=\Gamma_M^N\xi.
\)
There exists a data-dependent integer \(N_*\), independent
of \(M\), such that, for every \(N\ge N_*\) and \(M\ge r-1\),
the finite transposition solution
\((y_{N,M},Y_{N,M-1})\) exists uniquely and satisfies
\bel{eq:final}
\max_{0\le k\le N}\dbE\big[|y_{N,M}(t_k)-y(t_k)|^2\big]+
\dbE\int_0^T|Y_{N,M-1}(t)-Y(t)|_F^2\rd t
\le C\Big[\tau+\frac{(M+1-r)!}{(M+1)!}\Big],
\ee
where the constant \(C\) is independent of \(N\)
and \(M\).
\end{theorem}

\section*{Appendix}
\pdfbookmark[1]{Appendix}{appendix}

\setcounter{subsection}{0}
\setcounter{equation}{0}

\renewcommand{\thesubsection}{A.\arabic{subsection}}
\renewcommand{\theequation}{A.\arabic{equation}}

\renewcommand{\theHsubsection}{appendix.\arabic{subsection}}
\renewcommand{\theHequation}{appendix.\arabic{equation}}

\subsection{Proof of Lemma~\ref{lem:terminalapprox}}\label{pf_lem:terminalapprox}

\begin{proof}
We divide the proof into three steps.

\medskip
\noindent\textbf{Step 1. Conditional approximation on a dyadic mesh.}
For \(\nu\in\dbN\), set
\[
\delta_\nu=T\,2^{-\nu},
\qquad
t_{\nu,k}=k\delta_\nu,
\qquad
I_{\nu,k}=[t_{\nu,k-1},t_{\nu,k}),
\quad 1\le k\le2^\nu.
\]
Let \(e_\ell\) be the \(\ell\)-th canonical basis vector of
\(\dbR^d\), and define
\[
e_{\nu,k,\ell}
=
\delta_\nu^{-1/2}\ind_{I_{\nu,k}}e_\ell,
\qquad
1\le k\le2^\nu,\quad 1\le\ell\le d.
\]
Under the identification \(\fH=L^2(J,\lambda)\), this means
\(
e_{\nu,k,\ell}(\theta,m)
=
\delta_\nu^{-1/2}
\ind_{I_{\nu,k}}(\theta)\ind_{\{\ell\}}(m).
\)
These functions form an orthonormal family in \(\fH\).
Let \(\fH_\nu\) be their span and let
\[
P_\nu^{\mathrm{sm}}:\fH\longrightarrow\fH_\nu
\]
be the orthogonal projection. Define
\[
Z_{\nu,k,\ell}
=
\dbW(e_{\nu,k,\ell})
=
\frac{
W^\ell(t_{\nu,k})-W^\ell(t_{\nu,k-1})
}{\sqrt{\delta_\nu}}.
\]
Write \(Z_\nu\) for the vector of these \(m_\nu=d2^\nu\)
independent standard Gaussian coordinates, and set
\[
\cG_\nu=\sigma(\{Z_\nu\}\cup\cN),
\qquad
\eta_\nu=\dbE[\xi\,|\,\cG_\nu].
\]

The $\sigma$-algebras \(\cG_\nu\) are increasing. By continuity of
Brownian paths and density of the dyadic times,
\(
\sigma\big(\bigcup_{\nu\ge1}\cG_\nu\big)=\cF_T
\)
up to completion. The \(L^q\) martingale convergence theorem (see, e.g., \cite[Theorem 4.6.8]{Durrett19})
therefore gives
\bel{eq:terminal-conditional-conv}
\eta_\nu\longrightarrow\xi
\quad\text{in }L^q(\Omega;E).
\ee

By Corollary \ref{cor:cutoff}, \(\cG_\nu=\cG_{P_\nu^{\mathrm{sm}}}\). Then Lemma~\ref{lem:conditional} yields
\bel{eq:terminal-conditional-D}
D^j\eta_\nu
=
\bigl((P_\nu^{\mathrm{sm}})^{\otimes j}\otimes I_E\bigr)
\dbE[D^j\xi\,|\,\cG_\nu],
\qquad 1\le j\le r.
\ee
The projection averages each time variable over the corresponding dyadic subinterval without changing the index \(\ell\). Indeed, if
\(\theta\in I_{\nu,k}\), then
\(
(P_\nu^{\mathrm{sm}}h)(\theta,\ell)
=
\frac{1}{\delta_\nu}
\int_{I_{\nu,k}}h(s,\ell)\rd s.
\)
Thus, for
\(
\mathbf a
=
\bigl((\theta_1,\ell_1),\cdots,(\theta_j,\ell_j)\bigr),\)
with \(
\theta_i\in I_{\nu,k_i},
\)
formula \eqref{eq:terminal-conditional-D} gives
\[
\begin{aligned}
D^j_{\mathbf a}\eta_\nu
=
\frac{1}{\delta_\nu^j}
\int_{I_{\nu,k_1}\times\cdots\times I_{\nu,k_j}}
\dbE\big[
D^j_{((s_1,\ell_1),\cdots,(s_j,\ell_j))}\xi
\,\,|\,\cG_\nu
\big]
\rd s_1\cdots\rd s_j .
\end{aligned}
\]
Minkowski's integral inequality and conditional Jensen's inequality
imply
\[
\begin{aligned}
\|D^j_{\mathbf a}\eta_\nu\|_{L^q(\Omega;E)}
\le
\frac{1}{\delta_\nu^j}
\int_{I_{\nu,k_1}\times\cdots\times I_{\nu,k_j}}
\|D^j_{((s_1,\ell_1),\cdots,(s_j,\ell_j))}\xi\|_
 {L^q(\Omega;E)}
\rd s_1\cdots\rd s_j
\le
\esssup_{\mathbf s\in J^j}
\|D^j_{\mathbf s}\xi\|_{L^q(\Omega;E)}.
\end{aligned}
\]
Consequently, $\esssup_{\mathbf a\in J^j}
\|D^j_{\mathbf a}\eta_\nu\|_{L^q(\Omega;E)}
\le
\esssup_{\mathbf a\in J^j}
\|D^j_{\mathbf a}\xi\|_{L^q(\Omega;E)},$
for $ 1\le j\le r$.
Combining this estimate with
\(
\|\eta_\nu\|_{L^q(\Omega;E)}
\le\|\xi\|_{L^q(\Omega;E)},
\)
and Assumption \(\Xrq\) yields
\bel{eq:terminal-eta-bound}
\sup_{\nu\in\dbN}\Big[\|\eta_\nu\|_{L^q(\Omega;E)}
+
\sum_{j=1}^r
\esssup_{\mathbf a\in J^j}
\|D^j_{\mathbf a}\eta_\nu\|_{L^q(\Omega;E)}\Big]
\le K.
\ee

\medskip
\noindent\textbf{Step 2. Smooth approximation preserving the kernel
bounds.}
Fix \(\nu\). Since \(\eta_\nu\) is \(\cG_\nu\)-measurable,
the Doob--Dynkin lemma gives a Borel function
\(F_\nu:\dbR^{m_\nu}\to E\) such that
\(
\eta_\nu=F_\nu(Z_\nu)
\,\,\text{a.s.}.
\)
By the finite-dimensional identification of Malliavin--Sobolev
spaces with Gaussian Sobolev spaces, applied componentwise,
we have
\(
F_\nu\in W^{r,q}(\dbR^{m_\nu},\gamma_{m_\nu};E),
\)
where \(\gamma_m\) denotes the standard Gaussian probability
measure on \(\dbR^m\); see
\cite[Section~1.2, Remarks~1 and 2]{Nualart06}.
With the Gaussian Sobolev norm defined using the Hilbert norms
of the derivative tensors, the orthonormality of the grid
directions gives
\(
\|F(Z_\nu)\|_{\dbD^{r,q}(E)}
=
\|F\|_{W^{r,q}(\dbR^{m_\nu},\gamma_{m_\nu};E)}.
\)

Since \(E\) is finite-dimensional,
\(C_c^\infty(\dbR^{m_\nu};E)\) is dense in this Gaussian Sobolev
space. Hence there exists a sequence
\(
\{\Phi_{\nu,n}\}_{n\ge1}
\subset C_c^\infty(\dbR^{m_\nu};E)
\)
such that
\[
\Phi_{\nu,n}(Z_\nu)\longrightarrow F_{\nu}(Z_{\nu})=\eta_\nu
\quad\text{in }\dbD^{r,q}(E)
\quad\text{as }n\to\infty.
\]

We next derive approximation error bounds that are uniform in the time parameters and Brownian component indices of the Malliavin derivatives. 
Fix \(1\le j\le r\), and let \(H\in\dbD^{j,q}(E)\) be \(\cG_\nu\)-measurable.
Lemma~\ref{lem:conditional} yields
\(
D^jH
=
\bigl((P_\nu^{\mathrm{sm}})^{\otimes j}\otimes I_E\bigr)
\dbE[D^jH\,|\,\cG_\nu].
\)
Thus \(D^jH\) takes values in
\(\fH_\nu^{\otimes j}\otimes E\) almost surely. Set
\(
\mathcal I_\nu
=
\{(k,\ell):1\le k\le2^\nu,\ 1\le\ell\le d\}.
\)
Expanding its \(\fH_\nu^{\otimes j}\)-component in the
orthonormal tensor-product basis, write
\[
D^jH
=
\sum_{\mathbf i\in\mathcal I_\nu^j}
\bigl(e_{\nu,i_1}\otimes\cdots\otimes e_{\nu,i_j}\bigr)
\otimes H_{\mathbf i},
\]
where \(i_s=(k_s,\ell_s)\),
\(e_{\nu,i_s}=e_{\nu,k_s,\ell_s}\), and
\(H_{\mathbf i}\in L^q(\Omega;E)\).
Parseval's identity gives
\[
\|D^jH\|_{\fH^{\otimes j}\otimes E}^2
=
\sum_{\mathbf i\in\mathcal I_\nu^j}|H_{\mathbf i}|_E^2
\quad\text{a.s.}
\]

For almost every \((\theta_1,\cdots,\theta_j)\) with
\(\theta_s\in I_{\nu,k_s}\), and each choice of
\(\ell_1,\cdots,\ell_j\), only the basis tensor indexed by
\(\bigl((k_1,\ell_1),\cdots,(k_j,\ell_j)\bigr)\)
is nonzero at
\(\bigl((\theta_1,\ell_1),\cdots,(\theta_j,\ell_j)\bigr)\),
and its value is \(\delta_\nu^{-j/2}\). 
Consequently,
\(
D^j_{\mathbf a}H(\omega)
=
\delta_\nu^{-j/2}
H_{((k_1,\ell_1),\cdots,(k_j,\ell_j))}(\omega)
\)
for \((\dbP\otimes\lambda^j)\)-almost every
\((\omega,\mathbf a)\). Since each coefficient satisfies
\(
|H_{\mathbf i}|_E
\le
\|D^jH\|_{\fH^{\otimes j}\otimes E}
\,\,\text{a.s.},
\)
taking \(L^q(\Omega)\)-norms gives
\bel{eq:terminal-kernel-Sobolev}
\begin{aligned}
\esssup_{\mathbf a\in J^j}
\|D^j_{\mathbf a}H\|_{L^q(\Omega;E)}
=
\delta_\nu^{-j/2}
\max_{\mathbf i\in\mathcal I_\nu^j}
\|H_{\mathbf i}\|_{L^q(\Omega;E)}
\le
\delta_\nu^{-j/2}
\|D^jH\|_
 {L^q(\Omega;\fH^{\otimes j}\otimes E)}.
\end{aligned}
\ee

Set
\(
\varepsilon_\nu^\xi=\frac{2^{-\nu}}{r+1}.
\)
By the preceding Sobolev convergence,
we may choose \(n(\nu)\) sufficiently large and set
\(
\Phi_\nu=\Phi_{\nu,n(\nu)}
\)
such that
\bel{eq:terminal-finite-errors}
\|\Phi_\nu(Z_\nu)-\eta_\nu\|_{L^q(\Omega;E)}
\le\varepsilon_\nu^\xi
\ee
and
\bel{eq:terminal-derivative-errors}
\|D^j(\Phi_\nu(Z_\nu)-\eta_\nu)\|_
 {L^q(\Omega;\fH^{\otimes j}\otimes E)}
\le
\varepsilon_\nu^\xi\delta_\nu^{j/2},
\qquad 1\le j\le r.
\ee
Define
\[
\xi_\nu=\Phi_\nu(Z_\nu).
\]
For each \(1\le j\le r\), the difference
\(H=\xi_\nu-\eta_\nu\) is \(\cG_\nu\)-measurable and belongs to
\(\dbD^{j,q}(E)\). Applying
\eqref{eq:terminal-kernel-Sobolev} and
\eqref{eq:terminal-derivative-errors}, we obtain
\bel{eq:terminal-kernel-errors}
\begin{aligned}
&
\esssup_{\mathbf a\in J^j}
\|D^j_{\mathbf a}\xi_\nu-D^j_{\mathbf a}\eta_\nu\|_
 {L^q(\Omega;E)}
\le
\delta_\nu^{-j/2}
\|D^j(\xi_\nu-\eta_\nu)\|_
 {L^q(\Omega;\fH^{\otimes j}\otimes E)}
\le\varepsilon_\nu^\xi,
\qquad 1\le j\le r.
\end{aligned}
\ee
Combining \eqref{eq:terminal-eta-bound},
\eqref{eq:terminal-finite-errors}, and
\eqref{eq:terminal-kernel-errors}, we conclude that
\[
\begin{aligned}
&
\|\xi_\nu\|_{L^q(\Omega;E)}
+
\sum_{j=1}^r
\esssup_{\mathbf a\in J^j}
\|D^j_{\mathbf a}\xi_\nu\|_{L^q(\Omega;E)}
\le
K+(r+1)\varepsilon_\nu^\xi
\le K+1.
\end{aligned}
\]
This proves \eqref{eq:smooth-xi}. Moreover,
\eqref{eq:terminal-conditional-conv} implies
\[
\|\xi_\nu-\xi\|_{L^q(\Omega;E)}
\le
\varepsilon_\nu^\xi+\|\eta_\nu-\xi\|_{L^q(\Omega;E)}
\longrightarrow0.
\]

\medskip
\noindent\textbf{Step 3. Boundedness of derivatives of all orders.}
Since \(\Phi_\nu\in C_c^\infty(\dbR^{m_\nu};E)\),
\(\xi_\nu=\Phi_\nu(Z_\nu)\) is a bounded smooth cylindrical
random variable. Fix \(\nu\) and \(j\ge1\).
Index the coordinates of \(Z_\nu\) by pairs \((k,\ell)\).
For
\(
\mathbf a
=\bigl((\theta_1,\ell_1),\cdots,(\theta_j,\ell_j)\bigr)
\)
with \(\theta_s\in I_{\nu,k_s}\), the cylindrical derivative
formula \eqref{eq:cylinder} yields
\bel{eq:terminal-cylinder}
D^j_{\mathbf a}\xi_\nu
=
\delta_\nu^{-j/2}
\partial_{(k_1,\ell_1)}\cdots
\partial_{(k_j,\ell_j)}\Phi_\nu(Z_\nu),
\ee
for almost every \((\omega,\mathbf a)\in\Omega\times J^j\).
Here \(\partial_{(k,\ell)}\) denotes differentiation with respect
to the coordinate indexed by \((k,\ell)\).

All partial derivatives of \(\Phi_\nu\) are bounded. Hence,
after enumerating its coordinates by \(1,\cdots,m_\nu\), we obtain
\[
\begin{aligned}
\esssup_{(\omega,\mathbf a)\in\Omega\times J^j}
|D^j_{\mathbf a}\xi_\nu(\omega)|_E
&\le
\delta_\nu^{-j/2}
\max_{1\le i_1,\cdots,i_j\le m_\nu}
\sup_{x\in\dbR^{m_\nu}}
|\partial_{i_1}\cdots\partial_{i_j}\Phi_\nu(x)|_E
<\infty.
\end{aligned}
\]
Thus, for every \(j\ge1\), the map
\(
(\omega,\mathbf a)\mapsto D^j_{\mathbf a}\xi_\nu(\omega)
\)
belongs to \(L^\infty(\Omega\times J^j;E)\), with a bound
that may depend on \(\nu\) and \(j\).
This completes the proof.
\end{proof}

\subsection{Proof of Lemma~\ref{lem:picard-derivative}}\label{pf-lem:picard-derivative}

\begin{proof}
\noindent\textbf{Step 1. Construction and moment bounds.}
Fix \(\nu\). We proceed by induction in \(m\), proving
simultaneously that, for every \(k\ge1\) and
\(2\le p<\infty\),
\[
U^{\nu,m}(t)\in\dbD^{k,p}(\cU)
\quad\text{for almost every }t\in(0,T),
\]
and that, for every \(k\ge0\) and \(2\le p<\infty\),
\[
\esssup_{(t,\mathbf a)\in(0,T)\times J^k}
\|D^k_{\mathbf a}U^{\nu,m}(t)\|_{L^p(\Omega;\cU)}
<\infty.
\]
For \(k=0\), the derivative parameters are omitted.
These assertions hold for \(m=0\), since \(U^{\nu,0}=0\).

Assume that both assertions hold at iteration \(m\)
for every derivative order and every finite
integrability exponent.
Fix \(k\ge1\) and \(2\le p<\infty\).
Applying the induction hypothesis with exponent \(kp\) gives
\(
U^{\nu,m}(t)\in\dbD^{k,kp}(\cU)\)
for almost every \(t\in(0,T)\). 
Lemma~\ref{lem:FDB} therefore gives
\[
F^{\nu,m}(t)=f_\nu(t,U^{\nu,m}(t))
\in\dbD^{k,p}(E) \quad\text{for almost every }t\in(0,T).
\]
Then H\"older's inequality implies
\[
\begin{aligned}
\|D^j_{\mathbf a}F^{\nu,m}(t)\|_{L^p(\Omega;E)}
\le
\sum_{\pi\in\cP_j}
M_{\nu,|\pi|}
\prod_{A\in\pi}
\|D^{|A|}_{\mathbf a_A}U^{\nu,m}(t)\|_
 {L^{|\pi|p}(\Omega;\cU)},
\end{aligned}
\]
where
\(
M_{\nu,h}
=
\sup_{t,u}\|\partial_u^h f_\nu(t,u)\|_{\mathrm{op}}
<\infty.
\)
The induction hypothesis, applied with exponent \(|\pi|p\),
therefore yields
\[
\esssup_{(t,\mathbf a)\in(0,T)\times J^j}
\|D^j_{\mathbf a}F^{\nu,m}(t)\|_{L^p(\Omega;E)}
<\infty,
\qquad 1\le j\le k.
\]

Since \(\lambda(J)=dT<\infty\), Minkowski's integral inequality
gives
\[
\begin{aligned}
\|D^jF^{\nu,m}(t)\|_
 {L^p(\Omega;\fH^{\otimes j}\otimes E)}
&\le
\Big(\int_{J^j}
\|D^j_{\mathbf a}F^{\nu,m}(t)\|_{L^p(\Omega;E)}^2
\rd\lambda^j(\mathbf a)\Big)^{1/2}\\
&\le
(dT)^{j/2}
\esssup_{\mathbf a\in J^j}
\|D^j_{\mathbf a}F^{\nu,m}(t)\|_{L^p(\Omega;E)}.
\end{aligned}
\]
Integrating the resulting graph norm in time, we obtain
\(
F^{\nu,m}(\cd)\in L^p(0,T;\dbD^{k,p}(E)).
\)

Bochner integration in the Malliavin graph norm therefore gives
\[
D^k\Xi^{\nu,m}
=
D^k\xi_\nu-\int_0^T D^kF^{\nu,m}(s)\rd s,
\]
where \(\Xi^{\nu,m}\) is defined in \eqref{eq:Xi-m}.
Consequently, \(\Xi^{\nu,m}\in\dbD^{k,p}(E)\) for every
\(k\ge1\) and \(2\le p<\infty\), and
\(
\esssup_{\mathbf a\in J^k}
\|D^k_{\mathbf a}\Xi^{\nu,m}\|_{L^p(\Omega;E)}
<\infty.
\)
The bound may depend on \(\nu,m,k,p\).

The linear equation and the Clark--Ocone formula give
\begin{align}
y^{\nu,m+1}(t)
&=
\dbE[\Xi^{\nu,m}\,|\,\cF_t]
+\int_0^t F^{\nu,m}(s)\rd s,
\notag\\
(Y^{\nu,m+1})^{:\ell}(t)
&=
\dbE[D_t^\ell\Xi^{\nu,m}\,|\,\cF_t],
\qquad 1\le\ell\le d.
\label{eq:repr-m}
\end{align}
This settles the assertion \rf{w1206e1}.

For the first solution component $y^{\nu,m+1}$, the established regularity
\(
\Xi^{\nu,m}\in\dbD^{k,p}(E),
\,
F^{\nu,m}\in L^p(0,T;\dbD^{k,p}(E)),
\)
together with Lemma~\ref{lem:conditional}, Corollary \ref{cor:cutoff}, and Bochner integration in the Malliavin graph norm, implies
\beq
&y^{\nu,m+1}(t)\in\dbD^{k,p}(E),\\
\mbox{and}\q&D^j_{\mathbf a}y^{\nu,m+1}(t)
=
\ind_{\{\theta_*(\mathbf a)\le t\}}
\dbE[D^j_{\mathbf a}\Xi^{\nu,m}\,|\,\cF_t]
+
\int_0^t D^j_{\mathbf a}F^{\nu,m}(s)\rd s,\q  t\in[0,T].
\eeq
Conditional Jensen's inequality and Minkowski's integral inequality
therefore yield
\[
\begin{aligned}
&
\esssup_{(t,\mathbf a)\in(0,T)\times J^j}
\|D^j_{\mathbf a}y^{\nu,m+1}(t)\|_{L^p(\Omega;E)}
\\
&\qquad\le
\esssup_{\mathbf a\in J^j}
\|D^j_{\mathbf a}\Xi^{\nu,m}\|_{L^p(\Omega;E)}
+
T\esssup_{(s,\mathbf a)\in(0,T)\times J^j}
\|D^j_{\mathbf a}F^{\nu,m}(s)\|_{L^p(\Omega;E)}
<\infty.
\end{aligned}
\]
The order-zero bound follows from the same representation.

For the martingale integrand $Y^{\nu,m+1}$, the established regularity
\(\Xi^{\nu,m}\in\dbD^{k+1,2}(E)\) allows us to apply
Proposition~\ref{prop:CO}, which gives
\[
Y^{\nu,m+1}\in L^2(0,T;\dbD^{k,2}(E_d))
\]
and identifies its derivatives by \eqref{eq:COhigh}.
Moreover, \eqref{eq:COmoment} yields, for \(0\le j\le k\),
\[
\begin{aligned}
\esssup_{(t,\mathbf a)\in(0,T)\times J^j}
\|D^j_{\mathbf a}Y^{\nu,m+1}(t)\|_{L^p(\Omega;E_d)}
\le
\sqrt d\,
\esssup_{\mathbf b\in J^{j+1}}
\|D^{j+1}_{\mathbf b}\Xi^{\nu,m}\|_{L^p(\Omega;E)}
<\infty,
\end{aligned}
\]
where the tuple \(\mathbf a\) is omitted when \(j=0\).
By Minkowski's integral inequality and the finiteness of
\(\lambda(J)\), these bounds imply, for almost every \(t\),
\[
D^jY^{\nu,m+1}(t)
\in L^p(\Omega;\fH^{\otimes j}\otimes E_d),
\qquad 0\le j\le k.
\]
Lemma~\ref{lem:graph-p} consequently gives
\[
Y^{\nu,m+1}(t)\in\dbD^{k,p}(E_d)
\quad\text{for almost every }t.
\]

Combining the two components proves the asserted kernel moment
bounds and gives
\[
U^{\nu,m+1}(t)\in\dbD^{k,p}(\cU)
\quad\text{for almost every }t.
\]
Since \(k\ge1\) and \(2\le p<\infty\) were arbitrary, this closes
the induction.

\smallskip
\noindent\textbf{Step 2. The equation on the active interval.}
Fix \(k\ge1\). Since
\(\Xi^{\nu,m}\in\dbD^{k+1,2}(E)\), it follows that
\(
D^k_{\mathbf a}\Xi^{\nu,m}\in\dbD^{1,2}(E)
\)
for almost every \(\mathbf a\in J^k\), with
\(
D_t^\ell(D^k_{\mathbf a}\Xi^{\nu,m})
=
D^{k+1}_{(\mathbf a,(t,\ell))}\Xi^{\nu,m}.
\)

Define
\(
M_{\mathbf a}(t)
=
\dbE[D^k_{\mathbf a}\Xi^{\nu,m}\,|\,\cF_t].
\)
The Clark--Ocone representation yields a version with continuous sample paths satisfying
\[
M_{\mathbf a}(t)
=
M_{\mathbf a}(0)+\int_0^t Z_{\mathbf a}(s)\rd W(s),
\]
where
\(
Z_{\mathbf a}^{:\ell}(t)
=
\dbE\big[
D^{k+1}_{(\mathbf a,(t,\ell))}\Xi^{\nu,m}
\,\big|\,\cF_t
\big],\)
for \(1\le\ell\le d.
\)

We now identify the Malliavin derivatives of
\(y^{\nu,m+1}\) and \(Y^{\nu,m+1}\) and show that they satisfy
\eqref{eq:diff-picard} on \([\theta_*(\mathbf a),T]\). Differentiating the first line of
\eqref{eq:repr-m} and applying \eqref{eq:condD}, we obtain
\[
D^k_{\mathbf a}y^{\nu,m+1}(t)
=
M_{\mathbf a}(t)
+
\int_{\theta_*(\mathbf a)}^t D^k_{\mathbf a}F^{\nu,m}(s)\rd s
\]
for almost every \(t\ge \theta_*(\mathbf a)\). The lower integration limit follows
from adaptedness and Corollary~\ref{cor:cutoff}, which imply
\[
D^k_{\mathbf a}F^{\nu,m}(s)=0
\quad\text{for almost every }s<\theta_*(\mathbf a).
\]
Similarly, \eqref{eq:COhigh} gives
\(
D^k_{\mathbf a}(Y^{\nu,m+1})^{:\ell}(t)
=
Z_{\mathbf a}^{:\ell}(t)
\)
for almost every \(t\ge \theta_*(\mathbf a)\).

Consequently, setting
\[
u(t)=M_{\mathbf a}(t)
+\int_{\theta_*(\mathbf a)}^t D^k_{\mathbf a}F^{\nu,m}(s)\rd s,
\qquad
v(t)=Z_{\mathbf a}(t),
\qquad t\in[\theta_*(\mathbf a),T],
\]
gives representatives of the two derivative processes, with
\(u(\cd)\) continuous, and
\[
\rd u(t)
=
D^k_{\mathbf a}F^{\nu,m}(t)\rd t
+v(t)\rd W(t).
\]
Moreover, differentiating $\Xi^{\nu,m}$ in \eqref{eq:Xi-m} and using the vanishing
of the driver derivative before \(\theta_*(\mathbf a)\), we obtain
\[
u(T)
=
D^k_{\mathbf a}\Xi^{\nu,m}
+\int_{\theta_*(\mathbf a)}^T D^k_{\mathbf a}F^{\nu,m}(s)\rd s
=
D^k_{\mathbf a}\xi_\nu.
\]
This proves \eqref{eq:diff-picard}.

Finally, since \(y^{\nu,m+1}(t)\) and \(Y^{\nu,m+1}(t)\) are
\(\cF_t\)-measurable, Corollary~\ref{cor:cutoff} gives
\[
D^k_{\mathbf a}y^{\nu,m+1}(t)=0,
\qquad
D^k_{\mathbf a}Y^{\nu,m+1}(t)=0
\]
for \((\dbP\otimes\mathrm{d}t)\)-almost every
\((\omega,t)\in\Omega\times(0,\theta_*(\mathbf a))\).
This completes the proof.
\end{proof}

\end{document}